\documentclass[11pt,a4paper]{article}
\usepackage[T1]{fontenc}
\usepackage[utf8]{inputenc}
\usepackage{lmodern,amsmath,amssymb,amsthm,mathtools,booktabs,microtype}
\usepackage[margin=25mm,top=23mm,bottom=23mm,footskip=12mm]{geometry}
\usepackage{enumitem,needspace}
\usepackage[numbers,square,sort&compress]{natbib}
\usepackage[hidelinks,bookmarksnumbered=true,pdfencoding=auto,psdextra]{hyperref}
\hypersetup{pdftitle={Testing independence from one pair of paths},
  pdfauthor={Elena Boguslavskaya},
  pdfsubject={Independence, Stochastic Transport Calculus and limits on statistical power},
  pdfkeywords={Independence of processes, characteristic functions, codifference,
    L\'evy processes, stochastic transport calculus, Appell Integral Transform,
    permutation tests, fractional Brownian motion}}
\setlist[enumerate]{label=\textup{(\roman*)},topsep=4pt,itemsep=3pt,leftmargin=2.1em}
\setlist[itemize]{topsep=4pt,itemsep=3pt,leftmargin=2.1em}
\numberwithin{equation}{section}
\newtheorem{theorem}{Theorem}[section]
\newtheorem{lemma}[theorem]{Lemma}

\newtheorem{corollary}[theorem]{Corollary}
\theoremstyle{definition}
\newtheorem{definition}[theorem]{Definition}
\newtheorem{example}[theorem]{Example}
\newtheorem{remark}[theorem]{Remark}
\newcommand{\E}{\mathbb E}
\newcommand{\PP}{\mathbb P}
\newcommand{\R}{\mathbb R}
\newcommand{\D}{\mathcal D}
\newcommand{\dhat}{\widehat d}
\newcommand{\Cov}{\operatorname{Cov}}
\newcommand{\Var}{\operatorname{Var}}
\newcommand{\op}{O_{\PP}}
\newcommand{\spb}{o_{\PP}}
\newcommand{\pr}{\xrightarrow{\PP}}
\newcommand{\law}{\xrightarrow{\mathrm{law}}}
\newcommand{\dd}{\,\mathrm d}
\newcommand{\ii}{\mathrm i}
\newcommand{\eps}{\varepsilon}
\newcommand{\doi}[2]{\href{https://doi.org/#1}{#2}}
\newcommand{\arxiv}[1]{\href{https://arxiv.org/abs/#1}{arXiv:#1}}

\newcommand{\repoURL}{https://github.com/colena/testing-path-independence}
\newcommand{\ghfile}[2]{\href{\repoURL/blob/d65894432366a292329d1e0a1dde9ffe0d987e61/#1}{#2}}
\newcommand{\repfile}[2]{\ghfile{replication/#1}{#2}}

\newcommand{\supref}[1]{\href{https://raw.githubusercontent.com/colena/testing-path-independence/d65894432366a292329d1e0a1dde9ffe0d987e61/supplement/testing_path_independence_supplement.pdf\#page=\getpagerefnumber{supp:#1}}{\ref*{supp:#1}}}
\newcommand{\supeqref}[1]{\textup{(\supref{#1})}}

\title{Testing independence from one pair of paths}
\author{Elena Boguslavskaya\thanks{Brunel University of London.
  E-mail \href{mailto:elena@boguslavsky.net}{\texttt{elena@boguslavsky.net}}.}}
\date{}
\begin{document}
\maketitle
\begin{abstract}
We investigate what can be learned about the independence of two random
processes from a single pair of observed paths, how little information
is sufficient to establish dependence, and how close a statistical test
can come to the best performance mathematically possible.

Two counters jump up or down at every ring of a common clock. Yet their
covariance is zero at every pair of times. Stochastic Transport
Calculus~\citep{Foundations} leads us to ask what happens when we
multiply two unbiased estimates. Each squared increment estimates the
expected number of rings. The bias in their product is that very number.

What if the clock stays silent? Suppose our Poisson clock rings once an
hour on average. If our five per cent test must be valid for every
independent L\'evy pair, even an hour of continuous observation gives
power at most \(65.1\%\). We find the sharp bound for bivariate L\'evy
processes and approach it with increasingly frequent readings.

For bivariate L\'evy processes at a fixed time step, we can choose
six frequency pairs in advance that decide independence from exact
joint and marginal characteristic function values. Any five can fail.

Can we do as well as someone who sees the Gaussian paths behind
our readings? In our model of transformed fractional Brownian
motions we attain the best limiting average power against two
opposite local correlations at the same adjacent times. Our limiting
power is the same for either sign.
\end{abstract}

\setlength{\abovedisplayskip}{5pt plus 2pt minus 2pt}
\setlength{\belowdisplayskip}{5pt plus 2pt minus 2pt}
\section{Introduction. One pair of paths}\label{sec:intro}

In his 1926 paper Yule described an experiment with 300 numbered
counters in a bag. He drew a counter, noted the number and put it back. The successive sums of ten draws
gave him one path. Ten fresh draws gave him another. He made
600 such pairs. The mean of their correlations was only \(0.0093\).
Yet 16 of the correlations were at least \(0.9\) in absolute value
\citep[Table~IX and Fig.~17, pp.~34--35]{Yule}.
\emph{What would we have concluded had we seen just one pair?}

Would a longer record help? In 1974 \citet{GN} showed how often
a regression of one independent random walk on another appeared
significant. In 1986 \citet{Phillips} explained why the usual
\(t\)-test can become more misleading as the record grows.
For two independent Brownian motions \citet{ESW} calculated the
second moment of the continuous-time correlation of their levels. Its square
root is about \(0.49\), however long the interval. Even distance
correlation can remain large for independent random walks \citep{ZX}.

Let us try an experiment with two counters of our own. Yule could
obtain a large correlation from independent paths. Can every
cross-covariance vanish when each path tells us exactly when the
other moves?

We start both counters at zero. At each ring of a Poisson clock we
toss two fair coins independently. For each head we move the
corresponding counter up one unit and for each tail down one.
We write \(N_t\) for the number of rings by time \(t\), \(\lambda>0\)
for the rate and \(\eps_k,\eta_k\) for the two signs at ring \(k\).
Then
\[
 X_t=\sum_{k=1}^{N_t}\eps_k,\qquad Y_t=\sum_{k=1}^{N_t}\eta_k ,
\]
where the signs are mutually independent and independent of \(N\).
Given the clock, the sums are independent with mean zero. Hence
\(\E X_sY_t=0\) for all \(s,t\). Even if we knew all these covariances
we would miss the one thing the counters share.

\subsection{What happens when we multiply two readings?}

How can we tell whether two noisy readings estimate the same quantity?
In Stochastic Transport Calculus
\citep[Definition~2.1 and Proposition~3.1]{Foundations} we compare
their means for every value of the unknown parameter. If the means
agree throughout, the readings represent the same function.
If each admissible mean has a unique representative and the product
is again admissible, we can multiply the means and find the reading
that represents their product. What if we multiply the readings?

Let us try to recover the expected number of rings in one interval
of length \(\delta\). Call the actual count \(K\) and the two increments
\(U,V\). Given \(K\), each increment is a sum of \(K\) independent
fair signs, so \(\E[U^2\mid K]=\E[V^2\mid K]=K\). We now have
two unbiased estimates of \(\lambda\delta\). Does their product
estimate \((\lambda\delta)^2\) without bias? By conditional independence,
\[
 \E[U^2V^2]-\E[U^2]\,\E[V^2]
   =\E[K^2]-(\E K)^2=\Var K=\lambda\delta .
\]
If we take the second increment from an independent copy, the bias
disappears. With the common clock, subtracting \(\lambda\delta\)
from each square gives two readings of mean zero whose mean product
is exactly the bias we have just found.

Here we have varied the rate. In Section~\ref{sec:operator} we fix
the law of the noise and vary the readings by adding shifts.
How can we measure the bias without knowing \(\lambda\)?

\subsection{What does one more reading tell us?}

Suppose a ring produces increments \((1,1)\) and the next produces
\((-1,1)\). The products cancel. If we square each increment first,
each ring contributes one. To allow for drift we centre the increments
before squaring. For \(m\) pairs of increments of duration \(\delta\)
we write \(\dhat_{22}(\delta,m)\) for the sample covariance of the two
columns of squared centred increments, with divisor \(m\).
Writing \(\pr\) for convergence in probability, we shall find
\begin{align*}
 m\,\dhat_{22}(1/m,m)&\pr N_1,
       &&\text{on the unit interval},\\
 \dhat_{22}(\delta,m)&\pr \E N_\delta=\lambda\delta,
       &&\text{at fixed step }\delta>0 .
\end{align*}
With a finer grid we recover how many times the clock \emph{rang}.
With a longer record we estimate how often it rings \emph{on average}
in time \(\delta\). The first number can be zero when the second is positive.

Indeed, with probability \(e^{-\lambda}\) the clock never rings in
the first hour. Two independent processes which never move would
give us exactly these paths. If we require level \(\alpha\) for
every independent L\'evy pair, we can reject on this record with
probability at most \(\alpha\). Even if we detect every ring, our power
cannot exceed \(1-(1-\alpha)e^{-\lambda}\). At one ring per hour
on average, a five per cent test has power at most \(65.1\%\) in
an hour, even with continuous observation.

\subsection{From the counters to two processes}

For two real-valued processes observed at the same equidistant points
of an interval \(I\) we test
\begin{equation}\label{eq:null}
 H_0:\quad \sigma(X_t:t\in I)\ \text{and}\ \sigma(Y_t:t\in I)
                \ \text{are independent}.
\end{equation}
We assume right-continuous paths with left limits, determined by
a countable dense set of times including the right endpoint if present.
We take readings to be exact unless we say otherwise. Why restrict the laws? Any two deterministic
paths are independent. A test of level \(\alpha\) for all independent
paths could therefore reject with probability at most \(\alpha\)
on \emph{every} record. We ask what becomes possible under three
observation schemes.

\paragraph{Did the paths jump together?}
\citet{JT} tested for common jumps on a fixed interval. Even if we
knew that none had occurred, the silent clock shows why we could
not infer independence. For bivariate L\'evy processes we find the
sharp power bound at level \(\alpha\) for all independent L\'evy
pairs. We approach it by reading more often. For the counters we
also find the first two terms of the loss on a finite grid
(Sections~\ref{sec:operator}--\ref{sec:levy}).

\paragraph{How many comparisons decide independence?}
If we keep the step fixed and observe a bivariate L\'evy process
for longer, the increments give us independent copies of one
infinitely divisible pair \((U,V)\). With finite fourth moments,
\citet{Pierre} showed that the covariance of the squared centred
coordinates decides independence. \citet{Sclove} used it to construct
an asymptotic test. We show that even if we know both marginal laws
and every other moment through degree four, we cannot dispense with
\(\E[U^2V^2]\) in general.

What if the fourth moments do not exist? \citet{Csorgo} used empirical
characteristic functions to test independence. With finite first
moments, the distance covariance of \citet{SRB} measures the discrepancy
between the joint characteristic function and the product of the
marginals over a continuum of frequencies.

For infinitely divisible pairs, \citet{RZ96,RZ} used two relative
signs and chose a scale from the marginal laws. Could one comparison
suffice? We fix two rate-one compound Poisson marginals with jumps
uniform on \(\{\pm1,\pm2,\pm3\}\). Whatever single frequency pair we
choose, some coupling hides common jumps of rate \(1/3\) at every
duration. This rate is sharp.

We compare the joint characteristic function with the product of
the marginals, counting \((u,v)\) and \((-u,-v)\) once by conjugacy.
With known marginals two off-axis pairs suffice. Before we know the
marginals, \emph{every list of five can fail}. Six suffice, or eight
on a Cartesian grid. Counting the required marginal values too gives
a minimum of twelve in either case. With data, two locations moving
towards zero suffice for our permutation test without moment
assumptions. Every predetermined sequence of single pairs can fail
(Sections~\ref{sec:long}--\ref{sec:empirical}).

\paragraph{How much information do we retain?}
\citet{EVY} proposed comparing correlations at two resolutions.
For Brownian paths we find a surprise. With left endpoints throughout,
a five per cent test that rejects for large absolute standardised
changes has power below five per cent in the limit at every
\(0<|r|<1\), where \(r\) is the Brownian correlation. Rejecting for
small absolute changes gives power above five per cent.

Can we do better even if we see only smooth transformations of the
Gaussian paths? At the same adjacent times we match the best limiting
average power for two opposite local correlations available from the
Gaussian inputs themselves (Section~\ref{sec:gaussian}).

Section~\ref{sec:sim} compares the tests on finite records. Lettered
references and tables prefixed by S lead to the
\ghfile{supplement/testing_path_independence_supplement.pdf}{supplement on GitHub}.

\section{From stochastic transport to a test}\label{sec:operator}

From \(n+1\) readings of each path we form \(m\ge2\) pairs
\((U_i,V_i)\), using only \(X\) for \(U\) and only \(Y\) for \(V\).
Under \eqref{eq:null} the columns are independent, even if entries
within a column are dependent. Increments give \(m=n\). For integrated
L\'evy paths we use two intervals per pair (Corollary~\supref{cor:integrated}).

\subsection{What if the products cancel?}
Do the readings move in the same direction? Do large moves occur
together? We use \(U,V\) for the sample columns and for a generic
pair when discussing its law. For a column \(z\) of length \(k\) we put
\(\bar z=k^{-1}\sum_{i=1}^k z_i\) and \(Q(z)=\sum_{i=1}^k(z_i-\bar z)^2\).
We centre the readings, \(u_i=U_i-\bar U,\ v_i=V_i-\bar V\), then
centre their squares using \(s_U^2=Q(U)/m,\ s_V^2=Q(V)/m\).
We obtain two sample covariances,
\begin{align}
 \dhat_{11}&=\frac1m\sum_i u_i v_i, \label{eq:d11}\\
 \dhat_{22}&=\frac1m\sum_i (u_i^2-s_U^2)(v_i^2-s_V^2).
 \label{eq:d22}
\end{align}
We suppress \(\delta,m\) in \(\dhat_{jk}\) when the sampling scheme is clear.

\begin{example}\label{ex:two}
Suppose we observe the two rings of Section~\ref{sec:intro}
on a grid of four intervals. We record \(1,-1,0,0\) in the first
column and \(1,1,0,0\) in the second. The products cancel, so
\(\dhat_{11}=0\). Why do we also get \(\dhat_{22}=0\)?
After centring the second column we have
\(\tfrac12,\tfrac12,-\tfrac12,-\tfrac12\). All four squares are equal.

We now refine the grid, keeping the jumps in separate cells. With \(m\) intervals
we have \(\bar U=0,\ \bar V=2/m\). Substituting in \eqref{eq:d11}
and \eqref{eq:d22} we get
\[
                m\dhat_{11}=0,\qquad m\dhat_{22}=2(1-2/m)(1-4/m) .
\]
At \(m=8\) the second expression gives us \(3/4\).
As \(m\) increases we recover both rings.
\end{example}

How should we combine the two comparisons? An isolated jump
\((x,y)\) contributes in the limit \(xy\) to \(m\dhat_{11}\)
and \(x^2y^2\) to \(m\dhat_{22}\). We square the first sum to
put it on the scale of the second and add them. To remove the units
of measurement we divide by \(Q(U)Q(V)\). Adding \(1/m\) then
simplifies the expression without changing the ranks.

\begin{definition}\label{def:test}
For \(Q(U)Q(V)>0\) we use
\begin{equation}\label{eq:stat}
 T_m=\frac{\dhat_{11}^{\,2}+\dhat_{22}/m}{s_U^2s_V^2}+\frac1m
     =\frac{\big(\sum_i u_i v_i\big)^2+\sum_i u_i^2v_i^2}{Q(U)Q(V)}.
\end{equation}
If either of the two columns is constant we put \(T_m=0\).
\end{definition}

By Cauchy--Schwarz, \(0\le T_m\le2\). We can shift either column
and multiply it by any nonzero constant without changing \(T_m\)
or any of its permuted values. In Section~\ref{sec:gaussian} we
shall use this fact with random multipliers.

\subsection{How stochastic transport gives us both coefficients}

To see why we subtracted \(s_U^2\), suppose we add noise \(U\) to an
unknown number \(x\). What function of the reading \(x+U\) has mean
\(x^2\)? More generally, for a prescribed function \(p\), called
the \emph{symbol}, we seek an observable \(f\) such that, for \(U\)
of law \(\mu_U\),
\begin{equation}\label{eq:averaging}
             (P_{\mu_U}f)(x)=\E f(x+U)=p(x).
\end{equation}
Averaging takes us from an observable to its mean function. When
this map is bijective, its inverse \(A_{\mu_U}\) takes us back
from the symbol to the observable. This is stochastic transport
for translations \citep[Definition~2.1 and Section~3.5]{Foundations}.
On polynomials of degree at most \(k\) we need only \(\E|U|^k<\infty\).
Indeed \(P_{\mu_U}\) preserves the leading term of each monomial,
so its matrix is triangular with unit diagonal. For \(p_j(x)=x^j\)
we obtain the first two Appell polynomials
\begin{equation}\label{eq:appell}
 (A_{\mu_U}p_1)(y)=y-\E U,\qquad
 (A_{\mu_U}p_2)(y)=(y-\E U)^2-\Var U .
\end{equation}
Indeed, centring \(x+U\) by \(\E U\) gives mean \(x\), but squaring
then gives mean \(x^2+\Var U\). We subtract the variance to recover \(x^2\).

How do we recover a product \(p(x)q(y)\)? For \((U,V)\) of law
\(\mu\), write \(P_\mu h(x,y)=\E h(x+U,y+V)\) and
\((p\otimes q)(x,y)=p(x)q(y)\). Where the joint inverse exists,
we multiply the symbols first and use \(A_\mu(p\otimes q)\)
\citep[Proposition~3.1]{Foundations}. Its mean is \(p(x)q(y)\).

Suppose instead we multiply the separate readings \(f=A_{\mu_U}p\)
and \(g=A_{\mu_V}q\). How far does their mean product miss the target?
By \eqref{eq:averaging} the error is
\begin{equation}\label{eq:D}
 [\D_\mu(p\otimes q)](x,y)
 =\E[f(x+U)g(y+V)]-p(x)q(y).
\end{equation}
We need only the marginal inverses and integrable products.
For complex readings we use bilinear covariance and measure variation by
\(\E|Z-\E Z|^2\). Replacing \(V\) by an independent copy gives zero.
For the original pair, at the origin,
\begin{equation}\label{eq:cov}
 [\D_\mu(p\otimes q)](0,0)=\Cov\big(f(U),g(V)\big).
\end{equation}
For \(p=p_j,\ q=p_k\) we call this number \(d_{jk}\).

For the counters fix \(b=\lambda\delta\) and vary \(x,y\) in
\(s=x+U,\ t=y+V\). We have \(d_{11}=0\). Given \(K\) rings,
\(s^2-b\) and \(t^2-b\) are independent with means
\(x^2+K-b\) and \(y^2+K-b\). Their mean product is
\(\E[(x^2+K-b)(y^2+K-b)]=x^2y^2+b\).
By triangularity in two variables the unique polynomial with mean \(x^2y^2\) is
\[
 [A_\mu(p_2\otimes p_2)](s,t)=(s^2-b)(t^2-b)-b .
\]
The last subtraction removes exactly the bias \(d_{22}=b\) we wish to detect.

We can work without \(b\). Giving each observed pair mass \(1/m\)
in \eqref{eq:cov} yields \eqref{eq:d11} and \eqref{eq:d22}.
If population moments fail we use bounded exponentials
(Section~\ref{sec:long}). We explain the Appell Integral Transform
\citep{Atrans,BS} in Supplement~\supref{app:laplace}.

\subsection{The permutation test}\label{sec:rule}

How can we imitate independent pairing with a single record?
For fixed columns \(a,b\) and a uniform permutation \(\sigma\),
each \(\sigma(i)\) is uniform. Writing \(\E_\sigma\) for the average
over permutations with the columns fixed, we have
\[
 \frac1m\sum_i a_i b_i-\E_\sigma\!\left[\frac1m\sum_i a_i b_{\sigma(i)}\right]
 =\frac1m\sum_i a_i b_i-\bar a\,\bar b .
\]
For centred increments, their squares and exponentials of raw
increments we get \eqref{eq:d11}, \eqref{eq:d22} and \eqref{eq:F}.
This identity for products holds for every record. To calibrate a
test we must also know what shuffling does to the law of the score.

We keep \(U\) fixed and shuffle \(V\). Alongside the identity
\(\sigma_0\) we draw \(B\) independent uniform permutations
\(\sigma_1,\ldots,\sigma_B\) of \(1,\ldots,m\), independently of
the data. Write \(T_m^\sigma\) for the score on \((U_i,V_{\sigma(i)})\)
and \(T_m^{(j)}=T_m^{\sigma_j}\). With an independent uniform draw
\(W_{\rm tie}\) on \((0,1)\) to break ties, our rank is
\begin{equation}\label{eq:p}
 p_m=\frac{\#\{j:T_m^{(j)}>T_m^{(0)}\}
               +W_{\rm tie}\#\{j:T_m^{(j)}=T_m^{(0)}\}}{B+1},
 \qquad 0\le j\le B .
\end{equation}
We reject \eqref{eq:null} if \(p_m\le\alpha\). We keep \(B\)
fixed and assume \(1/(B+1)\le\alpha<1\). The tie count includes
\(j=0\). If the clock stays silent, all \(B+1\) scores agree and
\(p_m=W_{\rm tie}\). We then reject with probability \(\alpha\),
as we must to attain the bound in Section~\ref{sec:intro}. If we
set \(W_{\rm tie}=1\) instead, we get a conservative test that
never rejects on a silent record.

When can we shuffle? Rounding levels before differencing can destroy
the required symmetry even for independent paths with a common drift
\citep[cf.][]{LM}. We use separately resolved increments when available.
For L\'evy levels rounded to nearest we give a conservative bound in
Proposition~\supref{prop:certified} of Supplement~\supref{app:rounding}.

We shall use convergence on events, since a limiting ratio may be
defined only when its denominator is positive. By \(T_m\pr T\)
on \(E\) we mean \(\PP(E\cap\{|T_m-T|>\eta\})\to0\) for every \(\eta>0\).
We write \(\law\) for convergence in distribution. For \(a_m>0\),
\(\op(a_m)\) and \(\spb(a_m)\) denote terms which, divided by \(a_m\),
are bounded in probability or tend to zero in probability, respectively.

\begin{lemma}\label{lem:perm}
\textup{(i)} If the two columns are independent and the second is
exchangeable, \(p_m\) is uniform on \((0,1)\).

\textup{(ii)} For \emph{any} two fixed columns and a uniform
permutation \(\sigma\) we have
\begin{equation}\label{eq:permbound}
 \E_\sigma T_m^\sigma\le\frac1{m-1}+\frac1m ,
\end{equation}
with equality for nonconstant columns. In particular, if \(T_m\pr T\) on an event \(E\) and \(T>0\) almost surely there, then
\(\PP(E\cap\{p_m>\alpha\})\to0\).
\end{lemma}

\begin{proof}
\textup{(i)} We fix the first column and the unordered second column. Every
distinct arrangement of the latter is equally likely. By applying
the \(B\) independent permutations we obtain \(B+1\) exchangeable
scores, including the original. Given the unordered scores, the
original belongs to each group of ties with probability equal to its
relative size. We spread this mass uniformly over the corresponding
rank interval by using \(W_{\rm tie}\) in \eqref{eq:p}. This proves
the first assertion. See also \citep[Section~3.4]{HG}.

\textup{(ii)} We now fix both columns. Since \(\sum_i v_i=0\), we have
\[
 \E_\sigma[v_{\sigma(i)}v_{\sigma(j)}]=
 \begin{cases}
 Q(V)/m,&i=j,\\
 -Q(V)/[m(m-1)],&i\ne j.
 \end{cases}
\]
We multiply by \(u_i u_j\) and sum over all pairs for the first
identity below and over the diagonal alone for the second.
\begin{align}
 \E_\sigma\Big(\sum_i u_i v_{\sigma(i)}\Big)^2
   &=\frac{Q(U)Q(V)}{m-1},&
 \E_\sigma\sum_i u_i^2 v_{\sigma(i)}^2
   &=\frac{Q(U)Q(V)}{m} .\label{eq:permvar}
\end{align}
We divide by \(Q(U)Q(V)\) for nonconstant columns. Otherwise
\(T_m^\sigma=0\). By Markov's inequality the largest of the \(B\)
shuffled scores tends to zero in probability. On \(E\cap\{T>\eps\}\)
the probability of any shuffled score reaching \(T_m\) tends to zero.
Whenever \(T_m\) ranks strictly first,
\(p_m=W_{\rm tie}/(B+1)\le\alpha\). We let \(\eps\downarrow0\).
\end{proof}

\begin{remark}\label{rem:weight}
If we suspect cancellation, we can give the squared products a weight \(w>0\) chosen in advance. Putting
\[
 T_m(w)=\frac{(\sum_i u_i v_i)^2+w\sum_i u_i^2v_i^2}{Q(U) Q(V)},
 \qquad T_m=T_m(1),
\]
with the same convention for a constant column, we obtain from \eqref{eq:permvar} the conditional mean \(1/(m-1)+w/m\) for nonconstant columns. All the conclusions of Lemma~\ref{lem:perm} hold with this change to the bound.
\end{remark}

\subsection{Why not compare the levels?}\label{sec:levels}
Suppose we shuffle the levels of two independent Brownian motions.
As we read the paths more often, our original sample covariance tends almost surely to
\begin{equation}\label{eq:timecov}
 A=\int_0^1(X_t-\bar X)(Y_t-\bar Y)\dd t,\qquad
 \bar X=\int_0^1 X_t\dd t,\quad \bar Y=\int_0^1Y_t\dd t .
\end{equation}
We write \(D_X=\int_0^1(X_t-\bar X)^2\dd t\) and similarly for \(D_Y\).
By continuity, the second sum in the numerator of \eqref{eq:stat},
after division by \(Q(U)Q(V)\), tends to zero. Thus
\[
 T_m\longrightarrow \frac{A^2}{D_XD_Y}\quad\text{almost surely}.
\]
The limit is strictly positive almost surely. Indeed, conditionally on \(X\),
\(A=\int_0^1\{\int_u^1(X_t-\bar X)\dd t\}\dd Y_u\) is Gaussian with
positive variance unless \(X\) is constant. The Brownian levels are
dependent in time and are not exchangeable, so we cannot use
Lemma~\ref{lem:perm}(i). Part~(ii) still sends all \(B\) shuffled
scores to zero in probability. By destroying the time order we
therefore reject with probability tending to \emph{one} under
independence.

This is an instance of Yule's problem of nonsense correlations
\citep{Yule}. The second moment of the covariance is \(1/90\)
(Supplement~\supref{app:yule}), while that of the correlation is
approximately \(0.240522\) \citep[p.~1807]{ESW}. See also
\citep{ERZ,EHV,ZX}. We shall return to a comparison using the levels
at two resolutions in Section~\ref{sec:twores}. For now we can
avoid the difficulty simply by taking increments.

\section{How much can we learn on a fixed interval?}\label{sec:levy}\label{sec:bound}

In Section~\ref{sec:operator} we formed two empirical errors by
multiplying separately transported readings. What do they measure
when the distribution of a reading changes with every refinement
of the grid?

We take a bivariate L\'evy process \(Z=(X,Y)\) starting at zero.
To describe its continuous random variation we use the covariance
matrix \(c=(c_{ij})\) of its Brownian part per unit time. To find the rate of
simultaneous jumps we take the mass of the L\'evy measure \(\nu\)
off the axes,
\[
 D_{\rm off}=\{(x,y):xy\ne0\},\qquad \lambda=\nu(D_{\rm off})\in[0,\infty].
\]
For our counters \(\lambda\) is just the clock rate. In general,
\begin{equation}\label{eq:iff}
 X\text{ and }Y\text{ are independent}
 \quad\Longleftrightarrow\quad c_{12}=0\ \text{and}\ \lambda=0 .
\end{equation}
Indeed, under independence we have a diagonal Brownian covariance
matrix and jumps confined to the axes, by uniqueness of the L\'evy
triplet. Conversely the two conditions make the joint characteristic
exponent the sum of its marginal exponents. Applying this to disjoint
increments gives independence of the paths. For the link with L\'evy
copulas see \citep[Proposition~4.1]{KT}.

We take \(m=n\) and compare increments on \([0,1]\),
\[
 U_i=X_{i/n}-X_{(i-1)/n},\qquad
 V_i=Y_{i/n}-Y_{(i-1)/n},\qquad i=1,\ldots,n.
\]
For each \(n\) the pairs are independent and identically distributed,
so Lemma~\ref{lem:perm}(i) gives exact level under \eqref{eq:null}.
To find the power we follow the sums as the increments shrink.

\subsection{Counting the jumps that occurred}

What takes the place of our ring count if the jumps vary in size?
We write \(\Delta X_s=X_s-X_{s-}\), and similarly for \(Y\).
We can add the products of simultaneous jumps or square them first
to avoid cancellation. For the normalisation we also need the
variation of each path. We thus consider
\begin{align*}
 [X]_1&=c_{11}+\sum_{0<s\le1}(\Delta X_s)^2,
 & [Y]_1&=c_{22}+\sum_{0<s\le1}(\Delta Y_s)^2,\\
 [X,Y]_1&=c_{12}+\sum_{0<s\le1}\Delta X_s\Delta Y_s,
 & J&=\sum_{0<s\le1}(\Delta X_s\Delta Y_s)^2 .
\end{align*}
The first three quantities are the quadratic variations and
covariation. All four are finite almost surely, even without fourth
moments. In \citep[(3.8)--(3.9) and Lemma~8.3]{JT} the authors use
\(J\) to detect common jumps on the observed paths and prove convergence
for uncentred increments. We want to know if \(\lambda=0\).
Even when \(\lambda>0\) we may observe \(J=0\).

\begin{theorem}\label{th:levy}
For the increments of any two-dimensional L\'evy process we have, without any moment assumptions,
\begin{equation}\label{eq:levylimit}
 n\dhat_{11}\pr [X,Y]_1,\qquad
 n\dhat_{22}\pr J,\qquad Q(U)\pr[X]_1,\qquad Q(V)\pr[Y]_1 .
\end{equation}
On \(\{[X]_1[Y]_1>0\}\),
\begin{equation}\label{eq:Tjump}
 T_n\pr\frac{[X,Y]_1^2+J}{[X]_1[Y]_1}.
\end{equation}
The limit is strictly positive if \(c_{12}\ne0\) or if the two components have at least one common jump on \([0,1]\).
\end{theorem}

\begin{proof}
We first apply convergence of realised quadratic variation
\citep[Chapter~3]{JP} to \(X,Y\) and \(X+Y\). By polarisation this
also gives the limit of the sum of products of uncentred increments.
As \(\bar U=X_1/n,\ \bar V=Y_1/n\), we have
\[
 n\dhat_{11}=\sum_i U_i V_i-X_1Y_1/n,
 \qquad Q(U)=\sum_iU_i^2-X_1^2/n ,
\]
and a similar equality for \(Q(V)\). The last terms in these expressions tend to zero almost surely.

For the second coefficient we have by \eqref{eq:d22}
\[
 n\dhat_{22}=\sum_i u_i^2v_i^2-Q(U)Q(V)/n.
\]
We have just shown that \(Q(U)Q(V)/n=\spb(1)\). Further,
\[
 \sum_i |u_i^2v_i^2-U_i^2V_i^2|
 \le \max_i|u_i^2-U_i^2|\sum_i v_i^2
      +\max_i|v_i^2-V_i^2|\sum_i U_i^2 .
\]
Both maxima tend to zero almost surely by boundedness of the trajectories on \([0,1]\) and convergence of the two means to zero. The sums of squares are bounded in probability. It remains to show that \(\sum_i U_i^2V_i^2\pr J\).

We first isolate the finitely many jumps of \(Z\) of Euclidean norm greater than \(\eps>0\). For all sufficiently large \(n\) they occur in different intervals, and the increment over each of these intervals tends to the corresponding jump. On the remaining intervals the upper limit of the largest norm of an increment is at most \(\eps\). Indeed, from any sequence of shrinking intervals we can choose a subsequence with both endpoints tending to the same point. If both endpoints lie strictly to the left, or both to the right including the point itself, the difference tends to zero by the existence of the one-sided limits. Otherwise the limiting difference can only be the jump at this point, and we have already removed the intervals containing the larger jumps.

On the remaining intervals the sum of \(U_i^2 V_i^2\) is bounded by the largest value there of \(U_i^2+V_i^2\) times \(\sum_i(U_i^2+V_i^2)\). The latter sum is bounded in probability. The contribution of the small jumps to \(J\) is bounded by \(\eps^2\sum_s|\Delta Z_s|^2\). Letting \(\eps\) tend to zero we obtain \eqref{eq:levylimit}, and substitution in \eqref{eq:stat} gives \eqref{eq:Tjump}.

If the processes have a common jump then \(J>0\). If they have no common jumps then \([X,Y]_1=c_{12}\). In either case positivity of the numerator implies positivity of both quadratic variations.
\end{proof}

\begin{example}[The two counters]\label{ex:counters}
For the counters of Section~\ref{sec:intro} we have
\[
          [X]_1=[Y]_1=J=N_1,\qquad [X,Y]_1=\sum_{k=1}^{N_1}\eps_k\eta_k .
\]
Consequently on \(\{N_1>0\}\) the right hand side of \eqref{eq:Tjump} is
\[
 \frac{(\sum_{k=1}^{N_1}\eps_k\eta_k)^2+N_1}{N_1^2}.
\]
We can now finish Example~\ref{ex:two}. The two products cancel,
but \(J=2\). Dividing by \(2^2\), we get a limiting score of
\(1/2\). With a silent clock both columns are constant and we
reject with probability \(\alpha\).
\end{example}

For comparison, take a bivariate Brownian motion with standard
marginals and correlation \(r\). At each mesh the pairs
\((\sqrt n\,U_i,\sqrt n\,V_i)\) are independent copies of the same
normal pair. Its covariance of squares is \(2r^2\) by the Gaussian
fourth moment formula. Applying the law of large numbers to the
sample moments of the rescaled pairs we get
\[
 n\dhat_{11}\pr r,\qquad n^2\dhat_{22}\pr 2r^2,\qquad n\dhat_{22}\pr0.
\]
Squaring retains the Brownian signal at scale \(n^2\). At the scale
\(n\) at which we count common jumps, only the ordinary products
retain it. This is why we kept both terms in \eqref{eq:stat}.

\subsection{The greatest attainable power}

Could another statistic do better when we have seen no common
jump? For the counters the silent clock gave us a bound. For a
general L\'evy pair the paths may continue to move, even on this
event. The question is whether we can tell their law apart from
some law admitted under the null hypothesis.

\begin{theorem}\label{th:power}
Suppose that under the null hypothesis \(X,Y\) may be any two independent L\'evy processes. For the increments of Section~\ref{sec:levy} the probability of rejection by \eqref{eq:p} under this hypothesis is \(\alpha\) for every \(n\ge2\). For each fixed two-dimensional L\'evy process we have
\begin{equation}\label{eq:power}
 \lim_{n\to\infty}\PP(p_n\le\alpha)
 =\begin{cases}
    1,& c_{12}\ne0\ \text{or}\ \lambda=\infty,\\[2pt]
    1-(1-\alpha)e^{-\lambda},&c_{12}=0,\quad 0\le\lambda<\infty .
  \end{cases}
\end{equation}
In the second case the power of any test of level \(\alpha\) is bounded above by \(1-(1-\alpha)e^{-\lambda}\) for every \(n\), even if we are allowed to observe the two trajectories continuously.
\end{theorem}

\begin{proof}
We obtain exact level from Lemma~\ref{lem:perm}(i). We separate the event \(E\) of at least one common jump on \([0,1]\) from its complement. By Theorem~\ref{th:levy} the limit in \eqref{eq:Tjump} is strictly positive on \(E\), and for \(c_{12}\ne0\) on \(E^c\) as well. If \(\lambda=\infty\), then \(\PP(E)=1\), as we see by exhausting \(D_{\rm off}\) by sets of finite L\'evy measure. Applying part~(ii) of the lemma we obtain the first line of \eqref{eq:power} and, in all cases,
\[
                         \PP(E\cap\{p_n>\alpha\})\longrightarrow0 .
\]

Suppose now that \(c_{12}=0\) and \(\lambda<\infty\). The restrictions of the Poisson random measure to \(D_{\rm off}\) and to each of the two coordinate axes are independent. Including any deterministic compensation for the jumps in \(D_{\rm off}\) in the drift, we can write
\[
 (X,Y)=(X^0,Y^0)+L,
\]
where \(X^0,Y^0\) are independent L\'evy processes and \(L\) is an independent compound Poisson process with jumps in \(D_{\rm off}\). With probability \(e^{-\lambda}\) the process \(L\) is identically zero on \([0,1]\). Thus conditionally on \(E^c\) the distribution of the observations coincides with that of observations of \(X^0,Y^0\).

To include randomised tests, we write \(\varphi\) for the probability of rejection given the two trajectories. For any test of level \(\alpha\) we have \(0\le\varphi\le1\) and \(\E[\varphi\mid E^c]\le\alpha\). Consequently
\[
 \E[\varphi]
 =\E[\varphi\mathbf1_E]+e^{-\lambda}\E[\varphi\mid E^c]
 \le 1-e^{-\lambda}+\alpha e^{-\lambda}.
\]
For the test \eqref{eq:p} the conditional expectation is equal to \(\alpha\) for every \(n\) and, as we have just proved, the first term tends to \(\PP(E)\). This proves the theorem.
\end{proof}

For each alternative in the second case we use level control at
the independent residual law \((X^0,Y^0)\). Allowing all independent
L\'evy pairs includes every such law. Prescribing the marginals can
exclude it (Supplement~\supref{app:silence}). For pointwise asymptotic
level the same bound holds for the upper limit of power. On \([0,T]\)
we replace \(\lambda\) in the exponential by \(\lambda T\).

\subsection{What do we lose by observing on a grid?}

Suppose two rings give \((1,1)\) and \((-1,-1)\) between readings.
We see the same increments as if the clock had stayed silent. Restrict \(\varphi\) to the \(n+1\) grid readings. In the second case of Theorem~\ref{th:power} we condition on all \(n\) increments of the compound Poisson part \(L\) being
zero. The same argument gives the finite-grid bound
\begin{equation}\label{eq:gridbound}
 \E\varphi\le1-(1-\alpha)\PP(L_{1/n}=0)^n .
\end{equation}
What if the two jumps are \((1,1)\) and \((-1,1)\) as in
Example~\ref{ex:two}? We see \((0,2)\), a move on just one axis
that could also occur under independence. Yet we still know something
about the pair. Each ring changes both parities, so the two increments
must be odd together or even together. We use this restriction to
estimate the cost of observing on a grid.

\begin{theorem}[Cost of discrete observation]\label{th:gridloss}
For the counters of Example~\ref{ex:counters} we write \(P_n^*\)
for the supremum of power over randomised tests of level at
most \(\alpha\) for every independent L\'evy pair, based on the
\(n+1\) grid readings. For fixed \(\lambda>0\) and \(0<\alpha<1\),
as \(n\to\infty\),
\begin{equation}\label{eq:gridloss}
 1-(1-\alpha)e^{-\lambda}-P_n^*
   =(1-\alpha)e^{-\lambda}
     \left(\frac{3\lambda^2}{8n}+\frac{9\lambda^4}{128n^2}\right)
     +O(n^{-3}).
\end{equation}
\end{theorem}
\begin{proof}
Write \(b_n\) for the probability that at least one counter has zero
increment in a given cell. Given exactly two rings, each counter
returns to its starting value with probability \(1/2\), independently
of the other. The probability of at least one return is therefore
\(3/4\). Odd counts cannot give a return. Including a silent cell
and putting \(d=\lambda/n\), we obtain
\[
 b_n=e^{-d}\left(1+\frac{d^2}{2!}\frac34+O(d^4)\right).
\]
Why does \(b_n\) determine the optimum to this order? For an upper
bound we construct an independent compound Poisson pair on the axes.
Restricting its law to at most one jump per cell reproduces, up to a
common factor, the alternative masses on records with at least one
zero in every pair of increments. For a lower bound we match parities
and spend the remaining conditional level on sparse even increments.
In Supplement~\supref{app:bounds}, Theorems~\supref{th:finite}
and~\supref{th:enhanced} give
\(P_n^*=1-(1-\alpha)b_n^n+O(n^{-3})\).
Expanding the \(n\)th power gives \eqref{eq:gridloss}, with
\(9/128=(3/8)^2/2\).
\end{proof}

We can also attain the limiting power from complete paths or from
their time integrals (Supplement~\supref{app:grid}).

For \(\lambda=1\), \(n=128\) and \(\alpha=0.05\), the bounds
in \supeqref{eq:gridsharp} put \(P_{128}^*\) within \(4\cdot10^{-9}\)
of \(0.649489151\). The optimal loss is about \(0.103\) percentage
points. Our test based on \(T_n\) may lose more (Section~\ref{sec:sim}).

\emph{Open question.} For a given clock rate and \(n+1\) equally
spaced readings, how often can we detect the common clock while
keeping the probability of a false alarm at most \(\alpha\) for every
independent L\'evy pair? Can we determine \(P_n^*\) exactly?

\section{What a longer record tells us}\label{sec:long}

If the clock stays silent, only waiting longer can help.
For any bivariate L\'evy process and fixed \(\delta>0\), the increments
\[
 (U_j,V_j)=(X_{j\delta}-X_{(j-1)\delta},Y_{j\delta}-Y_{(j-1)\delta}),
 \qquad j=1,\ldots,m,
\]
are independent copies of \((U,V)=(X_\delta,Y_\delta)\).
Which products of separately transported observables would settle
the question of independence if we knew their means exactly?
In Section~\ref{sec:empirical} we estimate these means.

\subsection{The two signs}\label{sec:opposite}
For the counters we can compare parities by recording
\((-1)^U=e^{\ii\pi U}\) and \((-1)^V=e^{\ii\pi V}\).
To include arbitrary increments, even those without moments,
we vary the frequency in the bounded symbol \(e_u(x)=e^{\ii ux}\).
For the joint law \(\mu\) we write
\[
 \phi(u,v)=\E e^{\ii(uU+vV)},\qquad
 \phi_U(u)=\phi(u,0),\quad \phi_V(v)=\phi(0,v).
\]
Averaging multiplies \(e_u\) by \(\phi_U(u)\), so we divide by
\(\phi_U(u)\) to recover \(e_u\) in mean \citep[Section~3.5]{Foundations}.
For \(e_u\otimes e_v\) joint transport divides by \(\phi(u,v)\),
whereas separate transport divides by \(\phi_U(u)\phi_V(v)\).
All three functions are nonzero by the L\'evy--Khintchine formula.
Thus the error \eqref{eq:D} at the origin is
\begin{equation}\label{eq:fourier}
 \Psi(u,v):=[\D_\mu(e_u\otimes e_v)](0,0)
 =\frac{\phi(u,v)}{\phi_U(u)\phi_V(v)}-1 .
\end{equation}
Sample means can vanish. To avoid division we use
\begin{equation}\label{eq:Fpop}
 F(u,v)=\phi(u,v)-\phi_U(u)\phi_V(v)=\phi_U(u)\phi_V(v)\Psi(u,v).
\end{equation}
Independence is equivalent to \(F=0\) everywhere. For the shared clock
both parity signs equal \((-1)^{N_\delta}\), so
\(F(\pi,\pi)=1-(\E(-1)^{N_\delta})^2=1-e^{-4\lambda\delta}>0\).
At \(2\pi\) we would record only ones.

How many joint values must we check in general? We count each off-axis pair
\((u,v)\) as one \emph{effective location}, identifying it with
\((-u,-v)\) by conjugacy. The axes give the marginal values.
We call \((u,\pm v)\), \(u,v>0\), a \emph{block}. A fixed finite list
\(\mathcal E\) \emph{separates} a class of laws if \(F=0\) on it
implies independence throughout the class. Unless we specify otherwise
we consider all bivariate L\'evy laws.

\begin{center}
\small
\begin{tabular*}{\linewidth}{@{\extracolsep{\fill}}lcl@{}}
\toprule
\multicolumn{3}{@{}l}{\textit{Fixed locations. Minimum number for exact identification}}\\
\midrule
Marginals given before selection & 2 & Worst case over marginals, Theorem~\ref{th:known}\\
One list for all laws & 6 & Arbitrary locations, Theorem~\ref{th:long}\\
One product for all laws & 8 & Cartesian grid, Theorem~\ref{th:cart}\\
\midrule
\multicolumn{3}{@{}l}{\textit{Locations varying with \(m\). Consistency at each fixed dependent law}}\\
\midrule
No moment assumption & 2 & Minimum for \eqref{eq:longscore} and \eqref{eq:p}, Theorem~\ref{th:moving}\\
Moments of order \(4+\eps\) & 1 & Unequal rates suffice, Theorem~\ref{th:singlemoment}\\
\bottomrule
\end{tabular*}
\end{center}
In the last two rows we choose a deterministic list for each sample size
without using the marginal laws or the data, and keep \(B\) fixed.

What does a frequency pair tell us about jumps? Write
\(\phi(u,v)=\exp\{\delta\,\chi(u,v)\}\), where \(\chi\) is the continuous
characteristic exponent per unit time with \(\chi(0,0)=0\).
We call \(\chi(u,v)-\chi(u,0)-\chi(0,v)\) the mixed exponent.
Multiplying it by \(\delta\) and exponentiating gives \(1+\Psi\).
We cannot recover the imaginary part from this value alone, since
the phase is determined only modulo \(2\pi\). We therefore take
the real part after multiplying by \(\delta\),
\[
 R(u,v)=\log|\phi(u,v)|-\log|\phi_U(u)|-\log|\phi_V(v)|.
\]
This is the real part of the codifference of \(uU\) and \(-vV\)
in the convention of \citet[(2.1)]{RZ}. The drift and truncation terms cancel, giving
\begin{equation}\label{eq:real}
 R(u,v)=\delta\left\{-uvc_{12}
  +\int_{\R^2\setminus\{0\}}
     \operatorname{Re}\big[(e^{\ii ux}-1)(e^{\ii vy}-1)\big]\,\nu(\dd x,\dd y)\right\}.
\end{equation}
The integrand is bounded and \(O(x^2+y^2)\) at the origin.
By adding the values at \(v\) and \(-v\) we cancel the Gaussian term
and the product of sines. Every jump now contributes a nonnegative term,
\begin{equation}\label{eq:positive}
  R(u,v)+R(u,-v)
   =2\delta\int (1-\cos ux)(1-\cos vy)\,\nu(\dd x,\dd y).
\end{equation}
We differentiate \(\Psi\) to recover polynomial comparisons, estimate \(F\) from
data and add the two signs in \(R\) to isolate a nonnegative integral.
For the shared clock we find \(R(u,v)=\lambda\delta(1-\cos u)(1-\cos v)\).
How do we detect a common jump of \emph{any} size?

We use \eqref{eq:positive} as in the study of mixing
\citep[(8)--(11) and p.~282]{RZ96}, retaining both values separately to
detect Gaussian dependence. For one infinitely divisible vector
\citet[Proposition~3, (2.5) and Remarks~1--2]{RZ} discuss marginal atoms
and the choice of scale for known marginals. For stable laws see
\citet[Section~2]{AN} and \citet[(2.11) and Theorem~2.9]{MZ}.

\subsection{Why six locations?}\label{sec:six}
\begin{theorem}[Six fixed locations]\label{th:long}
For any \(\delta>0\), \(X,Y\) are independent if and only if \(F\)
vanishes on
\begin{equation}\label{eq:six}
 \mathcal E_6=\{(a,a),(a,-a):a\in\{1,\sqrt2,\sqrt3\}\}.
\end{equation}
Three blocks \((u_j,\pm v_j)\), \(1\le j\le3\), separate if and only
if \(u_i/u_j\) and \(v_i/v_j\) are irrational whenever \(i\ne j\).

No five locations separate, whatever their signs or positions. For any
five or fewer there is a dependent compound Poisson pair of rate one
with at most six distinct off-axis jump vectors for which \(F=0\)
at all the prescribed locations for every \(\delta>0\).
\end{theorem}

\begin{proof}
\emph{Step 1. Complete blocks.}
To detect every common jump we need at least one positive contribution
in \eqref{eq:positive} for each \(xy\ne0\). We claim that a nonempty
finite collection of blocks separates precisely when
\begin{equation}\label{eq:cover}
 H(x,y):=\sum_j(1-\cos u_jx)(1-\cos v_jy)>0
                 \qquad\text{whenever }xy\ne0.
\end{equation}
Indeed \(F=0\) implies \(R=0\) on the blocks. Summing
\eqref{eq:positive} we get \(\int H\dd\nu=0\), hence \(\nu(D_{\rm off})=0\).
From any one location in \eqref{eq:real} we get \(c_{12}=0\), proving
independence by \eqref{eq:iff}. Conversely, if \(H(x,y)=0\) for
some \(xy\ne0\), we take \((X,Y)=(xN,yN)\) with
\(N\) a Poisson process of rate one. In each block \(u_jx\) or \(v_jy\)
is a multiple of \(2\pi\). One exponential is therefore constant
and \(F=0\) throughout, although the two processes are dependent.

With three blocks and the stated irrational ratios, a nonzero \(x\)
can annul at most one first factor and a nonzero \(y\) at most one
second factor. One summand stays positive. If \(u_i/u_j=p/q\) with
\(p,q\in\mathbb N\), we take \(x=2\pi p/u_i=2\pi q/u_j\) and
\(y=2\pi/v_\ell\) for the remaining index \(\ell\). Then \(H(x,y)=0\).
Interchanging coordinates proves the claim for both ratios.
The three scales in \eqref{eq:six} meet both conditions.

Suppose we omit \((\sqrt3,-\sqrt3)\) from \eqref{eq:six}. We let the
counters jump together with magnitudes \(2\pi,2\pi/\sqrt2\).
At scale \(1\) the first exponential is constant, and at \(\sqrt2\)
the second is constant. This settles four locations. A correlation
of about \(-0.955\) between the fair signs cancels \(F(\sqrt3,\sqrt3)\)
while \(F(\sqrt3,-\sqrt3)\ne0\) (Supplement~\supref{sec:lattice}).
Can we get zero at \emph{any} five prescribed locations?

\emph{Step 2. The equations for five locations.}
We discard axis points and duplicates up to simultaneous negation.
If none remain, any off-axis Poisson jump will do.
Otherwise we write the locations as \((a_j,s_jb_j)\), with
\(a_j,b_j>0,\ s_j=\pm1\). To cancel the real parts in \eqref{eq:real},
we compute the contribution of a jump \(z=(x,y)\in D_{\rm off}\),
\begin{equation}\label{eq:jumpvector}
 g_j(z)=(1-\cos a_jx)(1-\cos b_jy)-s_j\sin(a_jx)\sin(b_jy).
\end{equation}
We seek a finitely supported law on \(D_{\rm off}\) with \(\E g_j(z)=0\)
for each \(j\). To cancel the imaginary parts we multiply \(z\) by
an independent fair sign. With this jump law \(\eta\) and rate one,
we obtain
\[
 \frac{\phi(a_j,s_jb_j)}{\phi_U(a_j)\phi_V(s_jb_j)}
 = \exp\left\{\delta\int(e^{\ii a_jx}-1)(e^{\ii s_jb_jy}-1)\dd\eta(x,y)\right\}.
\]
The integral has zero imaginary part by reflection and real part
\(\E g_j(z)=0\). This proves the desired equality for all durations.

\emph{Step 3. Interpolation by sines.}
For a small first phase in \eqref{eq:jumpvector}, the cosine loss
is quadratic while the sine is linear. A slight imbalance in the
probabilities of opposite ordinates can therefore cancel the loss.
Suppose \(r\ge1\) equations remain and we may choose \(x=kP\)
with \(P>0,\ k\in\mathbb N\), where each \(a_jP/(2\pi)\) is irrational.
Suppose also that we can use ordinates \(\pm y_\ell,\ y_\ell>0\),
\(1\le\ell\le r\), with \(\mathsf S=(\sin(b_jy_\ell))_{j,\ell}\) nonsingular.
For distinct \(b_j\)'s and unrestricted nonzero ordinates this is
always possible. Otherwise some nontrivial linear combination of the
sines would vanish for all \(y>0\). Taking odd derivatives at zero
through order \(2r-1\) gives, after factoring out the \(b_j\)'s, a
Vandermonde system in the distinct \(b_j^2\).

We choose \(k\) so that the representatives \(\theta_j\) of \(ka_jP\)
modulo \(2\pi\) are simultaneously small. Indeed, two of the first
\(M^r+1\) multiples of \((a_jP/(2\pi))_j\) modulo one fall in the same
one of \(M^r\) equal subcubes. For the positive difference \(k\)
of their indices we have \(|\theta_j|\le2\pi/M\).
We put \(C_j=\sum_\ell(1-\cos b_jy_\ell)\) and solve
\begin{equation}\label{eq:interp}
                  (\mathsf S w)_j=s_j C_j\tan(\theta_j/2).
\end{equation}
Since \(\mathsf S\) is fixed we can take \(M\) so large that
\(\|w\|_\infty<1\). We assign \((kP,\pm y_\ell)\) probabilities
\((1\pm w_\ell)/(2r)\). They sum to one and give
\[
 r\,\E g_j=(1-\cos\theta_j)C_j-s_j\sin\theta_j(\mathsf S w)_j=0 .
\]

\emph{Step 4. Meeting the hypotheses of Step~3.}
If two magnitudes in either coordinate have rational ratio, we use
that coordinate first and take one of the two as \(a_0\). Otherwise
we take any first magnitude \(a_0\). After interchanging coordinates
we restore positive first frequencies. We set \(P=2\pi q/a_0\), where
\(q\) clears the denominators of all rational \(a_j/a_0\).
For \(x=kP\) the corresponding \(g_j\)'s vanish. We have at most four
equations left, all with \(a_jP/(2\pi)\) irrational, and at most
three if we found a commensurable pair.

With no equations left we take \((P,1)\). For distinct remaining
\(b_j\)'s we use Step~3. Otherwise at most three equations remain.
We eliminate at least two by restricting \(y\) to nonzero multiples
of \(Q=2\pi/b_0\) for a repeated \(b_0\). If none remain, we take
\((P,Q)\). For a last magnitude \(b\), we use Step~3 with
\(r=1,\ y_1=Q\) if \(\sin(bQ)\ne0\), and take \((P,2Q)\) otherwise.

This proves the impossibility for five locations. Supplement~\supref{app:support}
reduces the support to at most three vectors before reflection, giving
the asserted six after reflection.
\end{proof}

\begin{remark}\label{rem:blocks}
We obtain the same minimum for \(R\). Learning the marginals
\emph{after} choosing five locations cannot help us. The independent
coupling agrees there. Even if we choose each location deterministically
from the preceding \(F\)-values alone, we can follow the zero answers
under independence and apply the construction to that list.
\end{remark}

\subsection{Knowing the marginals before choosing the locations}\label{sec:known}
For the original unit-jump marginals, \((\pi,\pi)\) alone suffices
(Supplement~\supref{sec:threshold}). How many locations do we need
in the worst case if we can choose them to suit the marginals?

\begin{theorem}[Two locations for given marginals]\label{th:known}
For given marginal laws of \(U,V\) at a known step \(\delta>0\), we can
choose \(a>0\) deterministically so that \((a,\pm a)\) separates
all their L\'evy couplings.

One location can fail even for two compound Poisson marginals of rate
one with jumps uniform on \(\{\pm1,\pm2,\pm3\}\). For every location
there is a coupling with common jump rate \(1/3\) for which \(F\)
vanishes at the chosen location for every duration. No larger rate can be guaranteed
for every location with these marginals.
\end{theorem}
\begin{proof}
We divide the marginal L\'evy measures of \(U,V\) by \(\delta\) to
obtain \(\nu_X,\nu_Y\) per unit time. We list their atoms and the
scales that hide them,
\begin{equation}\label{eq:avoid}
 C=\{z\ne0:\nu_X(\{z\})+\nu_Y(\{z\})>0\},\qquad
 \mathcal B=\{2\pi k/|z|:z\in C,\ k=1,2,\ldots\}.
\end{equation}
Both sets are countable since the measures are finite away from zero.
We choose \(a>0\) outside \(\mathcal B\) as in \citep[Remark~2]{RZ}.
To do so deterministically we start with \([1,2]\). At stage \(n\)
we list in increasing order the excluded scales with \(k\le n\),
\(1/n\le|z|\le n\) and combined atomic mass at least \(1/n\).
For each we retain the leftmost closed outer third avoiding it,
then the left third once more at the end of the finite stage.
The unique common point avoids every excluded scale.

For any coupling, the integrand of \eqref{eq:positive} at \(u=v=a\)
vanishes on \(D_{\rm off}\) only where \(x\) or \(y\) is a nonzero multiple of
\(2\pi/a\). These lines have zero \(\nu\)-measure by the choice of
\(a\). Thus if both discrepancies vanish, \(\nu(D_{\rm off})=0\) and
\eqref{eq:real} gives \(c_{12}=0\).

\emph{Construction of a dependent pair.}
For any \((u,v)\) we want \(F(u,v)=0\) with the given marginals.
We choose magnitudes and signs for common jumps and put the
remaining measures on the axes \citep[Section~2]{VV}.

We mark the four points \(0,u,2u,3u\) modulo \(2\pi\). Since the four
successive arcs add up to \(2\pi\), two of the points are at circular
distance at most \(\pi/2\). Taking the positive difference of their
indices, we obtain a \(k\in\{1,2,3\}\) such that
\(ku\equiv\theta\pmod{2\pi}\), \(|\theta|\le\pi/2\).
Similarly we choose \(\ell\in\{1,2,3\}\) such that
\(\ell v\equiv\eta\pmod{2\pi}\), \(|\eta|\le\pi/2\).

We use a common Poisson clock of rate \(1/3\). At each ring we
take a jump \((kS,\ell T)\), using independent copies of the pair of signs \((S,T)\) with distribution
\begin{equation}\label{eq:purecancel}
 \PP(S=e,T=f)=\tfrac14(1+\rho ef),\qquad
 \rho=\tan(\theta/2)\tan(\eta/2),\qquad e,f\in\{-1,1\}.
\end{equation}
Our choice of \(\theta,\eta\) gives \(|\rho|\le1\). Both signs are fair.
For each remaining magnitude in each marginal we use a separate
Poisson clock of rate \(1/3\) with independent fair signs. We take
all clocks independent of one another and of the marks. Each signed
jump size now has marginal rate \(1/6\).

Only the common jumps enter the mixed exponent. The imaginary part
vanishes by symmetry. For the real part per unit time we obtain
\[
 \tfrac13\big\{(1-\cos\theta)(1-\cos\eta)-\rho\sin\theta\sin\eta\big\}=0,
\]
since \(\sin t\tan(t/2)=1-\cos t\) throughout our interval, including
\(t=0\). Thus \(F(u,v)=0\) for every step length, although
\(\nu(D_{\rm off})=1/3\). We used the same marginals for every \((u,v)\).
In Supplement~\supref{app:known} we prove optimality of the rate \(1/3\).
\end{proof}

If all jumps have magnitude at most \(h>0\), we can simply take
\(0<a<2\pi/h\). An independent atomless draw of a positive scale
also avoids \(\mathcal B\) almost surely for each given law.
The qualification is important. For any realised scale \(a\),
\((X,Y)=((2\pi/a)N,N)\) with a common Poisson clock gives zero at
both locations.

\subsection{How many characteristic function values do we need?}\label{sec:cart}
Suppose we form two lists of frequencies and use every combination.
Completing the representatives displayed in \eqref{eq:six} gives \(3\cdot6=18\) locations.
Can we do better? We allow both signs in either list. How many values must we obtain if we
also need the marginals? We count each distinct argument once
per function, up to conjugacy. For example, \((u,v)\) and \((u,-v)\)
need two joint values but share the same two marginal evaluations.

\begin{theorem}[Eight locations and twelve values]\label{th:cart}
To separate all bivariate L\'evy laws with one fixed Cartesian product
we need at least eight effective locations. We can take
\begin{equation}\label{eq:eight}
 \mathcal E_8=\{1,\sqrt2\}\times\{-\sqrt2,-1,1,\sqrt2\}.
\end{equation}
For finite \(A,B\subset(0,\infty)\) a complete product of blocks
\(A\times(\pm B)\), where \(\pm B=B\cup(-B)\), separates if and only
if each of \(A,B\) contains two numbers with irrational ratio.

Among all fixed lists of comparisons \(F(u,v)=0\) separating all
bivariate L\'evy laws, we need at least twelve joint and marginal
characteristic function values in total. Both \(\mathcal E_6\)
and \(\mathcal E_8\) attain this minimum.
\end{theorem}

\begin{proof}
With complete blocks we can check the two lists separately.
For finite nonempty \(A,B\subset(0,\infty)\) we write
\(b_A(x)=\sum_{a\in A}(1-\cos ax)\) and similarly for \(B\).
In \eqref{eq:cover} we then have
\[
 H(x,y)=b_A(x)b_B(y).
\]
Suppose that two elements of \(A\) have an irrational ratio. Then for
\(x\ne0\) the corresponding products \(ax\) cannot both be multiples
of \(2\pi\), and \(b_A(x)>0\). Otherwise, fixing \(a_0\in A\), we may
take a common denominator \(q\) for the rational numbers \(a/a_0\),
\(a\in A\). We then have \(b_A(2\pi q/a_0)=0\). The same argument
applies to \(B\). By \eqref{eq:cover} we obtain the required equivalence
and, in particular, \eqref{eq:eight} since \(1/\sqrt2\) is irrational.
An empty product cannot determine independence.

\emph{Two rows.}
Take any list of \(N\) effective locations. Write \(p,q\) for the
numbers of distinct magnitudes in the two coordinates,
with \(p\le q\) after interchange. If all magnitudes on either side
are commensurable, a common period on that side and any nonzero jump
on the other give a dependent Poisson pair with \(F=0\) throughout.
Thus \(p,q\ge2\) are necessary.

Suppose \(p=2,\ N\le7\). Orient each location by conjugacy so its
first coordinate is positive. One row, of magnitude \(a_1\), has at
most three entries. Remove the \emph{other} row, of magnitude \(a_0\),
by taking \(x=kP,\ P=2\pi/a_0,\ k\in\mathbb N\). We may assume
\(a_1/a_0\) irrational, so \(a_1P/(2\pi)\) is irrational. If the surviving second magnitudes are distinct,
Step~3 of Theorem~\ref{th:long} applies. Otherwise we have a block
\((a_1,\pm b)\) and at most one further entry. We annul the block
by taking \(y\) among nonzero multiples of \(2\pi/b\) and handle the
last entry as in Step~4. After reflection all \(N\) comparisons
vanish for a dependent pair.

\emph{Cartesian products.}
If \(r,s\) magnitudes occur with both signs in the respective lists,
each magnitude pair contributes two locations unless both magnitudes
occur with a single sign. Hence
\begin{equation}\label{eq:gridcount}
 N=2pq-(p-r)(q-s)\ge pq .
\end{equation}
If \(N\le7\) then \(2\le p\le q\) forces \(p=2\), which we have
just ruled out. This proves the Cartesian minimum.

\emph{Counting all values.}
Return to an arbitrary separating list. We need \(N\) joint values,
\(p\) values of \(\phi_U\) and \(q\) of \(\phi_V\). If \(N\ge8\) the total
is at least twelve. Otherwise Theorem~\ref{th:long} gives \(N\ge6\)
and the two-row argument gives \(p,q\ge3\). Again the total is at least
twelve. We count \(6+3+3\) for \(\mathcal E_6\) and \(8+2+2\)
for \(\mathcal E_8\).
\end{proof}

We classify the separating products of size eight in
Supplement~\supref{app:cart}.
For compound Poisson marginals with possible drift, nonempty finite sets of
positive jump magnitudes and positive rates for both signs at each,
Theorem~\supref{th:one} gives the exact condition for one location.
For unrestricted laws, using only one relative sign per pair of
magnitudes raises the minimum from six to eight for arbitrary designs
and from eight to nine for products (Theorem~\supref{th:noblock}).

\subsection{Returning to the squared increments}\label{sec:degree}
Can we recover both polynomial comparisons from \eqref{eq:fourier}?
For the counters \(\phi(u,v)=\E[(\cos u\cos v)^K]\), by conditioning
on \(K\). Putting \(b=\lambda\delta\) and using \(\E z^K=e^{b(z-1)}\)
we get \(\Psi(u,v)=\exp\{b(1-\cos u)(1-\cos v)\}-1\).
The \(uv\) term vanishes. The term \(bu^2v^2/4\) gives \(2!\,2!\,b/4=b\)
upon differentiation at zero. We recognise \(d_{11}=0\) and \(d_{22}=b\).

\emph{For any pair with finite fourth moments we have}
\[
 \partial_u\partial_v\Psi(0,0)=-d_{11},\qquad
 \partial_u^2\partial_v^2\Psi(0,0)=d_{22}.
\]
\begin{proof}
We differentiate the two factors in
\(1+\Psi(u,v)=\E[(e^{\ii uU}/\phi_U(u))(e^{\ii vV}/\phi_V(v))]\).
At zero the first two derivatives of the first factor are
\[
 \ii(U-\E U),\qquad -\big((U-\E U)^2-\Var U\big)
\]
by the quotient rule. We recognise the readings in \eqref{eq:appell}
multiplied by \(\ii\) and \(\ii^2\) \citep[Section~3.5, (3.7)]{Foundations}.
The same holds for \(V\). Near zero both denominators stay away from
zero and have bounded first and second derivatives. Hence
\(C(1+U^2)(1+V^2)\) bounds all product derivatives through order two
in each variable and is integrable by Cauchy--Schwarz. Differentiating
under the expectation and using \eqref{eq:cov} gives
\(\partial_u^j\partial_v^k\Psi(0,0)=\ii^{j+k}d_{jk}\)
for \(j,k\in\{1,2\}\).
\end{proof}

Dividing out the marginals cancels any shifts in \(U,V\).
Differentiating \(F\) in \eqref{eq:Fpop} twice in each variable
would give \(\Cov(U^2,V^2)\), which can change with drift.

For infinitely divisible pairs \citet{Pierre} showed that \(d_{22}\)
alone decides independence. See also \citet[Section~2.1]{Sclove}
and \citet[(2.3)--(2.4) and Theorem~2.4]{Sclove83}.
Can we lower the degree? Write \(\mathcal M_d\) for the moments
\(\E[U^pV^q]\) with \(p,q\) nonnegative integers and \(p+q\le d\).

\begin{theorem}[Moments of degree four]\label{th:four}
For L\'evy increments at step \(\delta>0\), let \(\E|U|^4+\E|V|^4<\infty\) and put \(U_0=U-\E U\), \(V_0=V-\E V\). For the population counterpart of \eqref{eq:d22} we have
\begin{equation}\label{eq:four}
  d_{22}=\Cov(U_0^2,V_0^2)
      =2d_{11}^2+\delta\int x^2y^2\,\nu(\dd x,\dd y).
\end{equation}
The processes \(X,Y\) are independent if and only if \(d_{22}=0\). Hence \(\mathcal M_4\) determines independence. Even if we know both marginal distributions and all moments are finite, no rule based on \(\mathcal M_3\) determines independence for all such laws. The same is true if we are given the whole table \(\mathcal M_4\) except for \(\E[U^2V^2]\).
\end{theorem}

\begin{proof}
We compute the leading term of the sum in \eqref{eq:positive}
in two ways. Finite fourth moments make \(\Psi\) four times
continuously differentiable near zero by dominated convergence.
It vanishes on the axes, so its Taylor polynomial has only mixed
terms and starts with \(-d_{11}uv\). Taking the logarithm near one,
\begin{equation}\label{eq:logfour}
 R(u,v)=\log|1+\Psi(u,v)|
       =\operatorname{Re}\{\Psi(u,v)-\tfrac12\Psi(u,v)^2\}
            +O((|u|+|v|)^6).
\end{equation}
Why is a sixth-order remainder legitimate here? With \(s=|u|+|v|\),
we have \(\Psi=O(s^2)\). The logarithm contributes \(O(|\Psi|^3)=O(s^6)\),
while we differentiate the characteristic functions only through order four.
In \(R(u,v)+R(u,-v)\) only even powers of each variable survive,
since \(R(-u,-v)=R(u,v)\). Through degree four the only possible
term is \(u^2v^2\). Its coefficients in \(\Psi\) and \(\Psi^2\)
are \(d_{22}/(2!2!)\) and \(d_{11}^2\), respectively. Thus
\begin{equation}\label{eq:diaglimit}
 \lim_{t\to0}\frac{R(t,t)+R(t,-t)}{t^4}
       =\frac{d_{22}-2d_{11}^2}{2}.
\end{equation}

Let us now calculate the same limit by means of \eqref{eq:positive}.
We put \(u=v=t\) and divide by \(t^4\). For \(t\ne0\) the integrand,
apart from the factor \(2\delta\), satisfies
\[
 0\le g_t(x,y)=\frac{(1-\cos tx)(1-\cos ty)}{t^4}
       \le \frac{x^2y^2}{4},\qquad
 g_t(x,y)\longrightarrow\frac{x^2y^2}{4}.
\]
By Fatou's lemma and \eqref{eq:diaglimit} we have
\(\int x^2y^2\dd\nu<\infty\). By dominated convergence we now
obtain \((\delta/2)\int x^2y^2\dd\nu\) for our limit. Comparing with
\eqref{eq:diaglimit} gives \eqref{eq:four} without exponential moments.

Both terms on the right of \eqref{eq:four} are nonnegative. Suppose
\(d_{22}=0\). Then \(d_{11}=0\) and, since \(x^2y^2>0\) on \(D_{\rm off}\), we have
\(\nu(D_{\rm off})=0\). In this case \eqref{eq:real} gives
\(R(t,t)=-\delta c_{12}t^2\). On the other hand, by \eqref{eq:logfour}
we have \(R(t,t)=-d_{11}t^2+o(t^2)\). Hence \(c_{12}=0\), and independence
follows from \eqref{eq:iff}. The converse is immediate. Expanding the
centred squares we see that all the moments we need to calculate
\(d_{22}\) occur in \(\mathcal M_4\).

\Needspace{4\baselineskip}
Finally we replace the common clock by two independent Poisson clocks
of the same rate. The marginals stay the same and all moments exist.
In either model reversing either sign preserves the law, so all mixed
moments with an odd exponent vanish. Through degree four this leaves
only \(\E[U^2V^2]\). By Section~\ref{sec:intro} this entry is larger
by \(\lambda\delta\) for the common clock. This proves both claims.
\end{proof}

For Brownian motions on a common random clock see
\citet[Section~9.1]{BNS}.

For a bivariate Brownian motion, \(d_{22}=2\delta^2c_{12}^2\).
The squares reveal correlation at fixed step. As we saw after
Example~\ref{ex:counters}, that signal vanishes on the jump scale.

\section{From characteristic functions to a test}\label{sec:empirical}
Throughout this section we observe i.i.d.\ pairs of increments of a
bivariate L\'evy process at a fixed step \(\delta>0\). For our counters
the strong law gives \(\dhat_{22}\to\lambda\delta\) almost surely.
What can we learn without fourth moments?

\subsection{A fixed list of locations}\label{sec:longtests}
We estimate the unnormalised product error \eqref{eq:Fpop} by
\begin{equation}\label{eq:F}
 \widehat F_m(u,v)=
 \frac1m\sum_{j=1}^m e^{\ii(u U_j+v V_j)}
 -\left(\frac1m\sum_{j=1}^m e^{\ii u U_j}\right)
  \left(\frac1m\sum_{j=1}^m e^{\ii v V_j}\right).
\end{equation}
Near zero we can divide \(\widehat F_m\) by the product of the two
marginal averages, both one at zero. Applying Section~\ref{sec:degree}
to the empirical law gives mixed derivatives \(-\dhat_{11},\dhat_{22}\)
of this quotient, even without population moments.

In Example~\ref{ex:two} both sample covariances vanish. Yet the two
parity columns agree and have mean zero, so \(\widehat F_4(\pi,\pi)=1\)
precisely where we cannot divide. For i.i.d.\ pairs, separating equal
and unequal indices gives \(\E\widehat F_m=(1-1/m)F\).
To avoid cancellation over a finite nonempty
list \(\mathcal E\), we use
\begin{equation}\label{eq:longscore}
 S_m(\mathcal E)=\sum_{(u,v)\in\mathcal E}|\widehat F_m(u,v)|^2.
\end{equation}
This is the empirical distance covariance for counting measure on
\(\mathcal E\) \citep[Section~3, p.~3097]{DMMW}.
Infinite divisibility allows finite support here.
For full support see \citet[(22) and Lemma~3.2]{BKS}
and \citet[Theorem~4]{SS}.

Why distinguish the signs? With \(A=e^{\ii uU}-\phi_U(u)\) and
\(D=e^{\ii vV}-\phi_V(v)\) we get \(\E[AD]=F(u,v)\) and
\(\E[A\,\operatorname{conj}(D)]=F(u,-v)\). In the shared Cauchy
example of Table~\ref{tab:moving} at \(u=v>0\), the first vanishes
and the second is positive. We reserve bars for sample means.
Let \(C=C_m(u,v)\) be the sample cross-covariance matrix with divisor
\(m\), with rows for \((\cos uU_i,\sin uU_i)\) and columns for
\((\cos vV_i,\sin vV_i)\). Expanding the centred products gives
\[
 \widehat F_m(u,\pm v)=C_{11}\mp C_{22}+\ii(C_{21}\pm C_{12}).
\]
Adding the squared moduli cancels the cross terms. We obtain
\(2\sum_{j,k=1}^2 C_{jk}^2=2\|C\|_{\rm F}^2\), twice the squared Frobenius norm.
For related Fourier tests and features see \citet{Csorgo,Feu},
\citet[Section~4.2, (41)]{ZFGS}, \citet[Proposition~2 and Theorem~5]{JSG}
and \citet[Section~4.1]{Ren}. Integer harmonics \citep{GLMV,CR}
lose complete turns, as in Step~1 of Theorem~\ref{th:long}.

\begin{theorem}[Permutation of the increments]\label{th:longtests}
Before observing the paths we choose \(S_m(\mathcal E)\) or
\(\dhat_{22}\) in place of \(T_m\) in \eqref{eq:p}. We retain the
empirical marginals in \eqref{eq:F} even for known laws and use
one permutation across all locations in each draw. For a random
block we draw the scale independently of observations and rank
randomisation and keep it fixed across all pairings.

Under independence the rejection probability is \(\alpha\) for every
\(m\ge2\), without moment assumptions. Fix the law, \(\delta>0\),
\(B\) and \(1/(B+1)\le\alpha<1\).
\begin{enumerate}
\item For a fixed list, the power of \eqref{eq:longscore} tends to one
if and only if \(F\ne0\) at some listed location. For a block with a
random positive scale of fixed distribution this condition must hold
almost surely and then suffices.
\item For dependent processes with finite fourth moments the power
of the test using \(\dhat_{22}\) tends to one.
\end{enumerate}
\end{theorem}

\begin{proof}
Given the list, Lemma~\ref{lem:perm}(i) gives exact level.
For centred complex arrays \(a,b\) put \(q(a)=m^{-1}\sum_j|a_j|^2\).
For a uniform permutation \(\sigma\) we have
\begin{equation}\label{eq:complexperm}
 \E_\sigma\left|\frac1m\sum_j a_j b_{\sigma(j)}\right|^2
       =\frac{q(a)q(b)}{m-1}.
\end{equation}
Indeed \(\E_\sigma[b_{\sigma(j)}\operatorname{conj}(b_{\sigma(k)})]\)
is \(q(b)\) on the diagonal and \(-q(b)/(m-1)\) elsewhere.
Expanding the square and using \(\sum_j a_j=0\) proves the identity.

For a fixed list with a nonzero discrepancy, the strong law gives
\(S_m\to\sum_{\mathcal E}|F|^2>0\) almost surely. For centred
exponentials \(q(a),q(b)\le1\). By \eqref{eq:complexperm} the
conditional expectation of a permuted score is at most
\(|\mathcal E|/(m-1)\). In~(ii) the same strong law applied to
monomials through degree four gives \(\dhat_{22}\to d_{22}>0\)
by Theorem~\ref{th:four}. With \(a_j=(U_j-\bar U)^2-s_U^2\) and
\(b_j=(V_j-\bar V)^2-s_V^2\), \(q(a),q(b)\) tend almost surely to
\(\Var(U_0^2),\Var(V_0^2)\). Thus the conditional second moment
of the permuted coefficient tends to zero. By conditional Markov's
inequality and bounded convergence, the largest of the \(B\) shuffled
scores tends to zero in probability in both cases. With probability
tending to one the original ranks first, so \(p_m=W_{\rm tie}/(B+1)\le\alpha\).

If \(F\) vanishes throughout the list, every score tends to zero.
At location \((u_\ell,v_\ell)\) write \(A_\ell,D_\ell\) for the
centred exponentials above. Then \(\E[A_\ell D_\ell]=0\).
We compare the covariance matrices of the real and imaginary parts
of all \(A_\ell D_\ell\) under the joint law (\(\Sigma_{\rm obs}\))
and the product law (\(\Sigma_{\rm perm}\)).
By Lemma~\supref{lem:joint} of Supplement~\supref{app:clt} we get
\begin{equation}\label{eq:zerolimit}
 (mS_m^{(0)},\ldots,mS_m^{(B)})
 \law (\|G_{\rm obs}\|^2,\|G_{{\rm perm},1}\|^2,\ldots,\|G_{{\rm perm},B}\|^2),
\end{equation}
where the superscript denotes the pairing \(\sigma_j\) and the
Gaussian vectors are independent, centred and have the indicated
covariance matrices.

If \(\operatorname{tr}\Sigma_{\rm perm}
=\sum_\ell(1-|\phi_U(u_\ell)|^2)(1-|\phi_V(v_\ell)|^2)=0\),
one exponential is constant at each location and the power is
\(\alpha\). Otherwise the permuted squared norms have continuous
laws of unbounded support, being sums of nonnegative multiples of
independent \(\chi^2_1\) variables with some positive weight. There
are no limiting ties. We count the permuted scores above the original,
\[
 q_{\rm perm}(t)=\PP(\|G_{{\rm perm},1}\|^2>t),\qquad
 K\mid G_{\rm obs}\sim\mathrm{Bin}(B,q_{\rm perm}(\|G_{\rm obs}\|^2)).
\]
From \eqref{eq:p} we get limiting power
\(\E\{[\alpha(B+1)-K]_0^1\}\), where \([x]_0^1=\min(1,\max(0,x))\).
With positive probability the original squared norm is below one
and all others exceed one, even when \(G_{\rm obs}=0\) almost surely.
Then \(K=B\) and we reject with probability strictly below one.
This proves necessity. For a random block we average over the scale
by bounded convergence.
\end{proof}

The covariance matrices can differ, so zero discrepancy may give power
above level, as for correlations in \citet{DR}. For fixed lists the minima for identification
are also the minima for consistency of this rank test. For fixed \(B\)
under kernel assumptions see \citet[Theorem~3]{RSS}. For the covariance
of squares with asymptotic calibration see \citet[Theorem~2.1]{Sclove}.
We use the upper tail of \(\dhat_{22}\), which can take negative values.

\subsection{Two locations approaching the origin}\label{sec:changing}
If we vary \(\mathcal E^{(m)}\) with the sample size, either implication
in Theorem~\ref{th:longtests}(i) can fail. For unit increments of a
bivariate Brownian motion with standard marginals and \(0<r<1\),
\[
 F(m,\pm m)=e^{-m^2}(e^{\mp rm^2}-1)\ne0 ,
\]
yet power tends to \(\alpha\) (Supplement~\supref{app:large}). Conversely,
when the shared process and both independent noises in
Table~\ref{tab:moving} are Cauchy,
\(F(m^{-1/8},m^{-1/8})=0\) for every \(m\), yet power tends to one.
We must compare the fluctuations before and after permutation.

For any jump \(x\ne0\) we can ensure \(0<|ax|<2\pi\) by taking \(a\)
small. How quickly can we let \(a\) decrease at fixed step?
For opposite diagonals with vanishing step see \citet[(4.2)--(4.5)]{Pap}.

\begin{theorem}[Two moving locations]\label{th:moving}
Fix \(\delta>0\), \(B\) and \(1/(B+1)\le\alpha<1\). For the statistic
\eqref{eq:longscore} and rule \eqref{eq:p}, among deterministic lists
chosen without the data or the marginal laws, the smallest uniform
bound on \(|\mathcal E^{(m)}|\) permitting consistency at every fixed
dependent bivariate L\'evy law is two. One choice is
\begin{equation}\label{eq:shrink}
 \mathcal E^{(m)}=\{(a_m,a_m),(a_m,-a_m)\},\qquad a_m=m^{-1/8}.
\end{equation}
More generally, for \(a_m>0,\ a_m\to0\), this block gives such
consistency if and only if
\begin{equation}\label{eq:sharpshrink}
                 \liminf_{m\to\infty}\sqrt m\,a_m^4>0 .
\end{equation}
Under independence the level is exactly \(\alpha\) for each \(m\ge2\).
\end{theorem}

\begin{proof}
Exchangeability gives exact level. We first bound the discrepancy
that survives at small frequencies. Suppose \(\nu(D_{\rm off})>0\).
Some \(K=\{1/L\le |x|,|y|\le L\}\) has positive finite measure since
these sets exhaust \(D_{\rm off}\). For small \(a>0\),
\(1-\cos(ax)\ge a^2x^2/4\) on \(K\), and similarly for \(y\).
By \eqref{eq:positive},
\[
 R(a,a)+R(a,-a)\ \ge\ \frac{\delta a^4}{8}\int_K x^2y^2\,\dd\nu>0.
\]
If instead \(\nu(D_{\rm off})=0\), dependence gives
\(|R(a,\pm a)|=\delta|c_{12}|a^2>0\). In either case at least one
modulus \(|R|\) exceeds \(ca^4\) for a law-dependent \(c>0\).
Since \(|F(u,v)|\ge|\phi_U(u)\phi_V(v)|\,|e^{R(u,v)}-1|\) and
\(R\to0\) at zero,
\eqref{eq:sharpshrink} eventually bounds the larger discrepancy
below by \(c'/\sqrt m\) for some \(c'>0\).

Each exponential in \eqref{eq:F} converges boundedly to one and
its variance tends to zero. Thus Chebyshev's inequality and
boundedness give \(\widehat F_m-F=\spb(m^{-1/2})\) for each sign,
so \(mS_m\) is bounded away from zero with probability tending to one.
In \eqref{eq:complexperm} both empirical variances of the exponentials
are bounded by one and tend to zero in probability. Hence
\(m\max_{1\le j\le B}S_m^{(j)}=\spb(1)\) by bounded convergence
and Markov's inequality, proving consistency.

For the converse in \eqref{eq:sharpshrink} we add independent
noise to the counters. Whenever the rate condition fails, Supplement~\supref{app:moving}
constructs a fixed dependent law for which the power tends to the
level along a subsequence.

\emph{Why one moving location can fail.}
Given lists of at most one point each, we need \emph{one} dependent
pair for which our test fails along a subsequence. Empty lists or
points on an axis give identical scores for every pairing. If these
occur infinitely often any dependent law will do.

Otherwise we choose \(m_j\ge2^j\) such that the points \((u_j,v_j)\)
have the same relative sign \(s=\operatorname{sgn}(u_jv_j)\).
Passing to a subsequence we can assume that
\(b_j=\min(|u_j|,|v_j|)\) stays away from zero or that \(b_j\le j^{-6}\).
We take unit steps. For step \(\delta>0\) we evaluate our processes
at \(t/\delta\) in place of \(t\).

To make \(F\) vanish we use a standard symmetric Cauchy process \(Z\).
Indeed \(|u_j+s v_j|=|u_j|+|v_j|\), so the joint characteristic
function of \((Z_1,sZ_1)\) factorises at every chosen location.
As in Table~\ref{tab:moving}, the observed score could still fluctuate
much more than the permuted scores. To control the fluctuations
we add independent noise,
\[
                    X=Z+L,\qquad Y=sZ+L'.
\]
We take \(L,L'\) independent compound Poisson processes of rate one,
independent of \(Z\). The common jumps of \(Z\) remain, and
\(F(u_j,v_j)=0\) since the noise contributes only marginal factors.

At \((u_j,v_j)\) we suppress \(j\) on \(A,D,v_A,v_D\) and put \(A=e^{\ii u_j X_1}-\phi_{X_1}(u_j)\) and
\(D=e^{\ii v_j Y_1}-\phi_{Y_1}(v_j)\). To keep \(v_A=\E|A|^2\) and
\(v_D=\E|D|^2\) from falling too quickly, we fix one jump law
for both noises and the entire subsequence. We give the centred
Laplace law of scale \(1/b_j\) weight
\(w_j=6/(\pi^2j^2)\), \(j\ge1\). At \(t=u_j,v_j\) the \(j\)th component
has characteristic function \(1/(1+(t/b_j)^2)\le1/2\).
Thus for the unit increment \(L_1\), \(|\phi_{L_1}(t)|\le e^{-w_j/2}\) and
\[
                       v_A,v_D\ \ge 1-e^{-w_j}\ge c/j^2 .
\]
If \(b_j\) stays away from zero the Cauchy factors give positive
constant lower bounds.

Conditionally on \(Z_1\), the squared moduli are independent and we have
\[
 \E(|A|^2\mid Z_1)=1-|\phi_{L_1}(u_j)|^2+
        |\phi_{L_1}(u_j)|^2\,|e^{\ii u_j Z_1}-e^{-|u_j|}|^2
\]
with a similar expression for \(D\). The second term on the right is at most four and its mean is at most \(1-e^{-2|u_j|}\). The covariance of the two conditional means is therefore bounded above by \(4\min(1-e^{-2|u_j|},1-e^{-2|v_j|})\le8b_j\). For \(b_j\le j^{-6}\) conditional independence gives
\[
       \frac{\E|AD|^2}{v_Av_D}\le1+\frac{8b_j}{v_Av_D}\le1+C b_jj^4 .
\]
Otherwise the ratio is bounded by the constant variance bounds
and \(|A|,|D|\le2\).

We standardise the factors as \(A/\sqrt{v_A},D/\sqrt{v_D}\).
They are bounded by \(Cj=O(\log m_j)\), since \(m_j\ge2^j\).
The observed and permuted covariance matrices have traces
\(\E|AD|^2/(v_Av_D)\) and one. Positive semidefiniteness bounds
each entry by the trace. In fixed dimension we may therefore pass
to a further subsequence on which both matrices converge.
As in \eqref{eq:zerolimit}, Lemma~\supref{lem:joint} now gives
\[
 \left(\frac{m_j S_{m_j}^{(b)}}{v_Av_D}\right)_{b=0}^B
 \law\big(\|G_{\rm obs}\|^2,\|G_{{\rm perm},1}\|^2,\ldots,
                   \|G_{{\rm perm},B}\|^2\big).
\]
Here \(b\) indexes the pairing. The multiplier preserves ranks.
The limiting Gaussian vectors are
independent. Each permuted vector has a covariance of trace one,
so its squared norm has unbounded support. The observed vector has
positive probability in the open unit ball, even if singular.
Thus with probability bounded away from zero the observed score
ranks last. Then \(p_{m_j}=(B+W_{\rm tie})/(B+1)\), which exceeds
\(\alpha<1\) with positive probability independent of \(j\).
\end{proof}

For \(a_m=m^{-\gamma}\), \(\gamma>0\), the threshold is therefore
\(\gamma=1/8\), with equality allowed. For unrestricted tails the minimum of two concerns
deterministic lists for this particular test. Choosing a scale
from the observations would require a separate argument.

\subsection{One location with a moment condition}
With moments just above order four, we can return to \(d_{22}\)
by looking near zero. On the diagonal the terms \(u^3v,u^2v^2,uv^3\)
can cancel exactly at fourth order (Supplement~\supref{app:singlemomentsim}).
We separate them by letting \(v\) approach zero a little faster than \(u\).

\begin{theorem}[One moving location]\label{th:singlemoment}
Fix \(\delta,B,\alpha\) as in Theorem~\ref{th:moving}.
Let \(0<a_m<1\), \(a_m\to0\), and put
\begin{equation}\label{eq:singlemoment}
 L_m=\log(1/a_m),\qquad
 \mathcal E^{(m)}=\{(a_m,a_m/L_m)\},\qquad
 \frac{\sqrt m\,a_m^2}{L_m}\longrightarrow\infty .
\end{equation}
The test based on \eqref{eq:longscore} and \eqref{eq:p} is consistent
at every fixed dependent law satisfying
\(\E|U|^{4+\eps}+\E|V|^{4+\eps}<\infty\) for some \(\eps>0\).
In particular, \(a_m=m^{-1/8}\) works without knowing \(\eps\).
Under independence the rejection probability is \(\alpha\) at every
\(m\ge2\), without a moment assumption.
\end{theorem}

\begin{proof}
Recall \(U_0=U-\E U,\ V_0=V-\E V,\ d_{11}=\E U_0V_0\). Put
\(\eta=\min(\eps,1)\). For \(Z=uU_0+vV_0\) and \(s=|u|+|v|\) we have
\[
 \log|\E e^{\ii Z}|=-\tfrac12\E Z^2+
 \tfrac1{24}\{\E Z^4-3(\E Z^2)^2\}+O(s^{4+\eta})
 \quad(s\downarrow0).
\]
Indeed, the remainder after degree four in \(e^{\ii z}\) is bounded
by \(C|z|^{4+\eta}\), by Taylor's formula on \(|z|\le1\) and the
triangle inequality elsewhere. Also \(\E|Z|^{4+\eta}=O(s^{4+\eta})\).
As in \eqref{eq:logfour}, the real part of the logarithm gives the
displayed expansion.

Subtracting the two marginal expressions eliminates the pure powers.
To identify the cubic terms, observe that
\(\E(x+U_0)^3=x^3+3x\E U_0^2+\E U_0^3\).
Since \(\E(x+U_0)=x\), we remove the linear error with the first
Appell polynomial. At zero shift we get
\[
 (A_{\mu_U}p_3)(U)=U_0^3-3(\E U_0^2)U_0-\E U_0^3 .
\]
Its covariance with \(V_0\) is \(d_{31}=\E U_0^3V_0-3d_{11}\E U_0^2\).
Interchanging the coordinates gives \(d_{13}\). We obtain
\[
 R(u,v)=-d_{11}uv+\tfrac16 d_{31}u^3v+
 \tfrac14(d_{22}-2d_{11}^2)u^2v^2+\tfrac16 d_{13}uv^3
 +O(s^{4+\eta}).
\]
At \(u=a=a_m,\ v=a/L,\ L=L_m\), these four monomials have
successively smaller orders. Since \(a^\eta\log^2(1/a)\to0\),
the remainder is \(o(a^4/L^2)\).
If \(d_{11}=0\) and the processes are dependent, then \(d_{22}>0\)
by Theorem~\ref{th:four}. Thus one of the first three coefficients
is nonzero. The first nonzero term dominates, so by the reverse
triangle inequality as in Theorem~\ref{th:moving} we obtain
\(|F(u,v)|\ge c a^4/L^2\) for all large \(m\), with \(c>0\)
depending on the law and the step.

For the sampling error we return to the centred exponentials \(A,D\)
of Section~\ref{sec:longtests} at \((u,v)\).
By \(|e^{\ii t}-1|\le |t|\) we have \(\|A\|_4=O(u)\) and
\(\|D\|_4=O(v)\), so \(\E|AD|^2=O(u^2v^2)\).
The average of the \(m\) products differs from \(F(u,v)\)
by \(\op(uv/\sqrt m)\), and subtracting
\(\bar A\bar D=\op(uv/m)\) gives \(\widehat F_m\).
The empirical variances are \(\op(u^2)\) and \(\op(v^2)\)
by their expectations. By \eqref{eq:complexperm} and conditional
Markov's inequality, the maximum absolute discrepancy among the
\(B\) permutations is \(\op(uv/\sqrt m)\). Both errors are
\(o_{\PP}(a^4/L^2)\) by \eqref{eq:singlemoment}. This proves
consistency. Exact level follows from Lemma~\ref{lem:perm}(i).
\end{proof}

For the counters, disjoint intervals gave us independent pairs.
Which comparisons can we trust when even disjoint increments
are correlated?

\section{What can we learn near a single time?}\label{sec:gaussian}

The clock could stay silent. Suppose two paths share variation on
every scale. Can we detect it near one time if we do not know how
each instrument transforms its input?

\subsection{Choosing the observations}
For two jointly Gaussian standard fractional Brownian motions
\(G=(G^1,G^2)^\top\) on \([0,1]\) we assume
\begin{equation}\label{eq:covG}
 \E[G_sG_t^\top]
    =\tfrac12(s^{2H}+t^{2H}-|t-s|^{2H})
     \begin{pmatrix}1&r\\ r&1\end{pmatrix},
 \quad \tfrac12\le H<1,\qquad -1\le r\le1 .
\end{equation}
Here \(H\) is the common Hurst index and \(r\) is the correlation of
the drivers at any common positive time. The readings can have a
different correlation. We observe only \(X_t=f(t,G^1_t),\ Y_t=g(t,G^2_t)\).
We take continuous deterministic \(f,g\), twice continuously
differentiable near \(\{t_*\}\times\R\) for \(t_*=1/2\). We require
both instruments to respond locally,
\begin{equation}\label{eq:slope}
 A_1=\partial_x f(t_*,G^1_{t_*}),\qquad
 A_2=\partial_x g(t_*,G^2_{t_*}),\qquad
 \PP(A_1 A_2\ne0)=1 .
\end{equation}
We need neither invertibility nor a transport representation of \(f,g\).
For an example from Stochastic Transport Calculus we transport
\(x^2,y^3\) separately under Gaussian translations, obtaining the
Appell polynomials \citep[Section~2.2]{Foundations}
\begin{equation}\label{eq:hermite}
 X_t=(G^1_t)^2-t^{2H},\qquad
 Y_t=(G^2_t)^3-3t^{2H}G^2_t .
\end{equation}
The slopes \(2G^1_{t_*},3((G^2_{t_*})^2-t_*^{2H})\) are nonzero
almost surely. Reversing both drivers
gives \(\E X_sY_t=0\) for all \(s,t\). Can we detect dependence
by squaring one reading? For the \emph{observed pair} \((X_1,Y_1)\)
both means vanish. Since \(\E[X_1\mid G^2_1]=r^2((G^2_1)^2-1)\),
\eqref{eq:cov} and the normal moments give
\(d_{11}=0,\ d_{12}=\Cov(X_1,Y_1^2)=36r^2\).

We have only one such product at time one. To obtain many pairs
we apply the empirical transport errors \eqref{eq:d11}--\eqref{eq:d22}
to local changes. Subtracting successive increments removes a linear
trend. We start triples \(\ell\) grid steps apart and write
\[
 \Delta^2_j Z=Z_{(j+2)/n}-2Z_{(j+1)/n}+Z_{j/n},\qquad
 j_i=\lfloor nt_*\rfloor+(i-1)\ell,\quad 1\le i\le m .
\]
We choose positive integers \(m,\ell\) with \(j_m+2\le n\) and compare
the \(m\) pairs
\begin{equation}\label{eq:rows}
  U_i=\Delta^2_{j_i} X,\qquad V_i=\Delta^2_{j_i} Y .
\end{equation}
To first order these are \(A_1\Delta^2_{j_i}G^1\) and \(A_2\Delta^2_{j_i}G^2\).
By using \(T_m\) we cancel both random slopes in every pairing.
For filtering and local variations see
\citep[Proposition~4]{AC} and \citep[Theorem~4.2]{PZ}.

Why specify all times in \eqref{eq:covG}? For Brownian motion \(W\),
let \(X_t=W_t,\ Y_t=W_1-W_{1-t}\). Each path determines the other.
Yet for even \(n\) the columns use increments on opposite sides
of \(1/2\), giving exactly the law for independent Brownian motions.
In \eqref{eq:covG} the same \(r\) governs all times, so our local
comparison can answer a question about the whole paths.

\subsection{Spaced triples}\label{sec:rate}
To reduce dependence within a column while retaining a common
local slope, we increase the spacing and shrink the window,
\begin{equation}\label{eq:window}
 m\to\infty,\qquad \ell\to\infty,\qquad m\ell/n\to0 .
\end{equation}
For example, we can choose
\begin{align}
 m=\lfloor n^{2/5}\rfloor,\quad &\ell=\lceil m^{1/4}\rceil
       &&\text{(power mesh)},\label{eq:mesh}\\
 m=\lfloor n/(\log n)^2\rfloor,\quad &\ell=\lceil\log n\rceil
       &&\text{(logarithmic mesh)}.\label{eq:logmesh}
\end{align}
We keep \(f,g,H\) fixed and unknown. For ranks we keep \(B\) fixed
with \(1/(B+1)\le\alpha<1\). To compare the rank
with a normal cutoff, we write \(N,\mathcal N_0,\ldots,\mathcal N_B\) for independent
standard normals, \(\Phi\) for their distribution function and \(z_p=\Phi^{-1}(p)\).

\begin{theorem}[Spaced triples]\label{th:g}
Under \eqref{eq:covG}--\eqref{eq:slope} and \eqref{eq:window}, the processes
\(X,Y\) are independent if and only if \(r=0\). For fixed \(r\),
\begin{equation}\label{eq:g}
 T_m\pr r^2 .
\end{equation}
We can use either of two rejection rules
\begin{equation}\label{eq:tests}
 p_m\le\alpha \qquad\text{or}\qquad mT_m>1+z_{1-\alpha/2}^2 .
\end{equation}
Each has limiting level \(\alpha\) and power tending to one at every fixed \(r\ne0\).
\end{theorem}

How small a correlation can we detect with \(m\) triples?

\begin{corollary}\label{cor:local}
Under the same assumptions with \(\sqrt m\,r_n\to h\in\R\),
\[
 (mT_m^{(0)},\ldots,mT_m^{(B)})
 \law (1+(\mathcal N_0+h)^2,1+\mathcal N_1^2,\ldots,1+\mathcal N_B^2).
\]
We count the permuted values exceeding the first in this limit.
Given \(\mathcal N_0\), their number is \(K\sim\operatorname{Bin}(B,2\Phi(-|\mathcal N_0+h|))\).
With \([x]_a^b=\min(b,\max(a,x))\), we obtain the respective limiting powers
\begin{equation}\label{eq:rankpower}
 \E\big\{[\alpha(B+1)-K]_0^1\big\},\qquad \PP(|\mathcal N_0+h|>z_{1-\alpha/2}).
\end{equation}
\end{corollary}

For \eqref{eq:hermite}, correlating second differences recovers
\(r\) up to the sign of \(A_1A_2\). Squaring removes this sign.
The sum of squared products, essential for the counters, contributes
just one to the local limit.

\paragraph{Why can we permute these differences?}
Our columns need not be exchangeable. We must approximate all \(B+1\)
scores at once. We standardise the driver differences at \(j_i\) by
\(n^H/\sigma_H\), where \(\sigma_H^2=4-2^{2H}\). By \eqref{eq:covG}
the resulting columns \(\xi,\eta\) have common covariance matrix
\(\Gamma\) and \(\E[\xi\eta^\top]=r\Gamma\). Writing \(\gamma_H(k)\)
for the correlation at lag \(k\) on the original grid, we have
\(\Gamma_{ij}=\gamma_H(\ell(i-j))\) (Supplement~\supref{app:approx}).
For the proof we whiten the driver differences and divide the observations by their local slopes,
\[
 a=\Gamma^{-1/2}\xi,\quad b=\Gamma^{-1/2}\eta,\qquad
 x=\frac{n^HU}{\sigma_H A_1},\quad y=\frac{n^HV}{\sigma_H A_2}.
\]
Whenever the inverse exists, the pairs \((a_i,b_i)\) are independent
with standard normal marginals and correlation \(r\).
Replacing \(U,V\) by \(x,y\) preserves every score almost surely,
even though the slopes depend on the paths. We write \(x_i^\circ=x_i-\bar x\)
and similarly for the other variables.

\begin{lemma}\label{lem:rows}
Under the assumptions of Theorem~\ref{th:g} the matrix \(\Gamma\) is
invertible for all sufficiently large \(n\). Whether \(r\) is fixed or
varies with \(n\), we have
\begin{equation}\label{eq:coupling}
 m^{-1}\sum_i\big(|x_i-a_i|^4+|y_i-b_i|^4\big)=\spb(1).
\end{equation}
If \(r=r_n=O(m^{-1/2})\), then in addition we have, jointly for the
identity and the \(B\) random permutations,
\begin{equation}\label{eq:lintransfer}
 m^{-1/2}\sum_i(x_i^\circ y_{\sigma(i)}^\circ-a_i^\circ b_{\sigma(i)}^\circ)=\spb(1).
\end{equation}
\end{lemma}

We prove the lemma in Supplement~\supref{app:approx}. The first estimate
controls squared products but loses a factor \(\sqrt m\) in the linear
sum. Hence we also need \eqref{eq:lintransfer}.

\begin{proof}[Proof of Theorem~\ref{th:g}]
We first replace the observations \(x_i,y_i\) by \(a_i,b_i\).
By Jensen's inequality \eqref{eq:coupling} holds also for the centred
variables. The empirical fourth moments of \(a_i,b_i\) are bounded in
probability. Changing one factor at a time and applying H\"older's
inequality, we obtain
\begin{equation}\label{eq:sqtransfer}
 \frac1m\sum_i\{(x_i^\circ y_{\sigma(i)}^\circ)^2-
                   (a_i^\circ b_{\sigma(i)}^\circ)^2\}=\spb(1)
\end{equation}
uniformly in \(\sigma\), as permutation leaves the fourth moments unchanged.
In the same way we can replace the second moments and the means of the
products. In particular,
\[
 \frac{Q(x)}m=\frac{n^{2H}Q(U)}{m\sigma_H^2 A_1^2}\pr1,\qquad
 \frac{Q(y)}m=\frac{n^{2H}Q(V)}{m\sigma_H^2 A_2^2}\pr1 .
\]

Taking \(\sigma\) to be the identity and applying the law of large numbers
to the pairs \((a_i,b_i)\), we obtain
\[
 m^{-1}\sum_i x_i^\circ y_i^\circ\pr r,\qquad
 m^{-1}\sum_i (x_i^\circ y_i^\circ)^2\pr1+2r^2 .
\]
Substituting in \eqref{eq:stat} we have \(T_m\pr r^2\).

At \(r=0\) the drivers and hence the paths are independent.
Conversely, if \(X,Y\) are independent we can reproduce their joint
law with independent drivers. Then \(T_m\pr0\), forcing \(r=0\).

To justify the rank at \(r=0\) we choose the permutations independently
of \(G^1,G^2\). Conditional on \(b\) and on
all the permutations, the vector with coordinates
\[
 Z_j=m^{-1/2}\sum_i a_i b_{\sigma_j(i)},\qquad 0\le j\le B ,
\]
is Gaussian with zero mean. The conditional variance of each coordinate
is \(m^{-1}\sum_i b_i^2\pr1\). For \(j\ne k\) the conditional covariance
is \(m^{-1}\sum_i b_i b_{\tau(i)}\), where
\(\tau=\sigma_k\circ\sigma_j^{-1}\) is a uniform permutation independent
of \(b\). Conditioning now only on \(b\), we see from \eqref{eq:permvar}
that this last expression has mean \(\bar b^2\) and variance
\((Q(b)/m)^2/(m-1)\).
Both vanish in probability. Thus the conditional covariance tends to
the identity. Averaging the conditional characteristic functions gives
\(B+1\) independent standard normals in the limit.

On centring, we subtract from each \(Z_j\) the same quantity
\(\sqrt m\,\bar a\bar b=\spb(1)\). For each permutation the mean of the
squared products tends to one by independence of the two Gaussian
columns. On the event \(Q(x)Q(y)>0\), whose probability tends to one, we
can write
\[
 mT_m^\sigma=
 \frac{(m^{-1/2}\sum_i x_i^\circ y_{\sigma(i)}^\circ)^2+
              m^{-1}\sum_i (x_i^\circ y_{\sigma(i)}^\circ)^2}
      {(Q(x)/m)(Q(y)/m)}
\]
and \eqref{eq:lintransfer}--\eqref{eq:sqtransfer} give
\[
 (mT_m^{(0)},\ldots,mT_m^{(B)})\law(1+\mathcal N_0^2,\ldots,1+\mathcal N_B^2).
\] Since the limiting variables are
independent, identically distributed and continuous, the rank of the
first one is uniform on the \(B+1\) possible positions. With the
randomisation in \eqref{eq:p} we obtain the uniform law on \((0,1)\).
For \(r\ne0\), consistency of the first test follows from \eqref{eq:g}
and Lemma~\ref{lem:perm}(ii). For the second test both assertions follow
from the limit law of \(mT_m\) under independence and \eqref{eq:g}.
\end{proof}

\begin{proof}[Proof of Corollary~\ref{cor:local}]
To isolate the effect of \(r_n\), we take independent standard normal
vectors \(a,z\) and write
\(b=r_na+\sqrt{1-r_n^2}\,z\). For a permutation \(\sigma\) we have
\[
 m^{-1/2}\sum_i a_i b_{\sigma(i)}=
 \sqrt m\,r_n\,m^{-1}\sum_i a_i a_{\sigma(i)}
 +\sqrt{1-r_n^2}\,m^{-1/2}\sum_i a_i z_{\sigma(i)} .
\]
For the identity the first average on the right tends to one. For a
uniform permutation it tends to zero by the conditional variance
calculation in the proof of Theorem~\ref{th:g}. Thus only the first
coordinate acquires the additional term \(h\) in the limit. As in the proof of Theorem~\ref{th:g}, the second sums are
asymptotically independent standard normals by conditioning on \(z\)
and the permutations. Centring subtracts \(\sqrt m\,\bar a\bar b=\spb(1)\).

Further, by the formula for the fourth moments of Gaussian random
variables, \(m^{-1}\sum_i(b_i^2-z_i^2)^2=\spb(1)\). Since
\(m^{-1}\sum_i a_i^4=\op(1)\), the Cauchy--Schwarz inequality allows
us to substitute \(z\) for \(b\) in the averages of the squared
products. These averages therefore tend to one. By H\"older's inequality
centring does not affect the limit. Applying \eqref{eq:lintransfer} and
\eqref{eq:sqtransfer} we obtain the first assertion.

There are no ties in the limit. Given \(\mathcal N_0\), the events
\(\{\mathcal N_j^2>(\mathcal N_0+h)^2\}\), \(1\le j\le B\), are independent with
probability \(2\Phi(-|\mathcal N_0+h|)\), giving the stated law of \(K\).
Integrating over \(W_{\rm tie}\) in \eqref{eq:p} gives the first
power in \eqref{eq:rankpower}. The second follows from the limit of
\(mT_m^{(0)}\).
\end{proof}

If we use \(T_m(w)\), we replace one by \(w\) in each limiting variable
by \eqref{eq:sqtransfer}. We keep the limiting ranks and make the same
replacement in the cutoff. For the choices \eqref{eq:mesh} and
\eqref{eq:logmesh} we can take \(r_n\) of order \(n^{-1/5}\) and
\((\log n)/\sqrt n\), respectively.

\begin{remark}\label{rem:scope}
Why do we fix \(f,g\)? Suppose we observe independent Brownian
motions through
\(f_n(t,x)=g_n(t,x)=t^3+n^{-4}x\). For each \(n\) the two derivatives
are different from zero. Since \(\Delta_j^2(t^3)=6(j+1)/n^3\), the
centred second differences of \(t^3\) have root mean square of order
\(m\ell/n^3\), whereas for the random terms the root mean square is
\(\op(n^{-9/2})\). Thus the common deterministic term predominates and
\(T_m\pr1\) although the two processes are independent. Consequently the
assertion concerning the level of the tests cannot hold uniformly over
all such transformations.
\end{remark}

We can now identify \(m^{-1/2}\) as the detection rate. Even if we
observe the drivers at the selected times, no test of asymptotic level
at most \(\alpha\) has power tending to one for bounded \(\sqrt m\,r_n\).
Both tests in \eqref{eq:tests} are consistent if
\(\sqrt m\,|r_n|\to\infty\) (Theorem~\supref{th:rate} in the supplement).

\subsection{Can we use adjacent triples?}\label{sec:adjacent}
Consecutive Brownian second
differences share an increment with opposite signs, giving correlation
\(-1/2\). Under independence the products of the two standardised
columns then have lag-one correlation \((-1/2)^2=1/4\).
For fixed \(\ell=s\ge1\), \(m\to\infty\) and \(m/n\to0\), we sum
the covariances of these products under independence to get the
limiting variance of their normalised sum,
\begin{equation}\label{eq:adjtau}
 \tau^2(H,s)=1+2\sum_{k=1}^\infty\gamma_H(sk)^2,\qquad
 \tau=\tau(H,s)>0 .
\end{equation}

\begin{theorem}[Fixed spacing]\label{th:adjacent}
Under \eqref{eq:covG}--\eqref{eq:slope} with this spacing,
\(T_m\pr r^2\) for fixed \(r\). If \(\sqrt m\,r_n\to h\in\R\), then
\begin{equation}\label{eq:adjlimit}
 (mT_m^{(0)},\ldots,mT_m^{(B)})
 \law \big(1+(h+\tau \mathcal N_0)^2,1+\mathcal N_1^2,\ldots,1+\mathcal N_B^2\big).
\end{equation}
We obtain the limiting powers by replacing \(\mathcal N_0+h\) by \(h+\tau \mathcal N_0\)
in \eqref{eq:rankpower} and in the law of \(K\). Under independence, both limiting rejection probabilities exceed \(\alpha\) whenever \(\tau>1\).
\end{theorem}

For Brownian motion we get \(\tau^2(1/2,1)=1+2(1/4)=3/2\).
Skipping every other triple gives \(\tau^2(1/2,2)=1\).
The familiar variance factor for correlated series \citep{Bartlett,Cliff}
affects only the first linear sum in \eqref{eq:adjlimit}. See also
\citet[Theorems~3.1--3.2 in the preprint]{RT} for studentisation in
stationary regression. Here we can estimate the correction from one path.

How can we double the mesh without estimating the slope? For \(s=1\)
and \(m\ge4\) we add consecutive second differences with weights
\(1,2,1\). The two intermediate readings cancel,
\[
 U_i^{[2]}=U_i+2U_{i+1}+U_{i+2}
 =X_{(j_i+4)/n}-2X_{(j_i+2)/n}+X_{j_i/n},\quad 1\le i\le m-2.
\]
We centre these \(m-2\) differences at their own mean in \(Q(U^{[2]})\).
Doubling the mesh multiplies the driver variance by \(2^{2H}\).
The ratio cancels the slope to first order, so we take
\[
 \widehat H=\left[\frac{\log(Q(U^{[2]})/Q(U))}{2\log 2}\right]_{1/2}^{1-1/m},
 \qquad \widehat\tau^2=\tau^2(\widehat H,1).
\]
We set \(\widehat H=1/2\) if \(Q(U^{[2]})Q(U)=0\) and correct only the observed score,
\begin{equation}\label{eq:adjcorrect}
 \widetilde T_m=
 \frac{\widehat\tau^{-2}(\sum_i u_i v_i)^2+\sum_i u_i^2v_i^2}{Q(U)Q(V)},
\end{equation}
keeping the same convention for a constant column.

\begin{corollary}\label{cor:adjcorrect}
Under the assumptions of Theorem~\ref{th:adjacent} with \(s=1\),
\(\widehat H\pr H\). If \(\sqrt m\,r_n\to h\in\R\), replacing
the observed statistic by \(\widetilde T_m\) gives the limiting powers
of the two rules in \eqref{eq:tests} as in
\eqref{eq:rankpower} with \(h\) replaced by \(h/\tau(H,1)\). Both corrected tests are
consistent if \(\sqrt m\,|r_n|\to\infty\).
\end{corollary}

We prove this and show why the level need only be asymptotic in Supplement~\supref{app:adjacent}.

\subsection{How much information do we retain?}\label{sec:efficient}
The correction restores the asymptotic level and leaves
a shift \(h/\tau\). Can we recover \(h\) by changing the weights?
We observe \(d\) distinct positive times \(t_1,\ldots,t_d\), with
\(d=m+2\) for adjacent triples and eventually \(d=3m\) for spaced
triples. With \(H,f,g\) fixed, we write \(P_r\) for the law of the
two drivers at these times and \(\E_r\) for expectation under \(P_r\).
For \(|r|<1\) we use the likelihood ratio \(L_r=\dd P_r/\dd P_0\).
For likelihood methods with fractional Gaussian noise see \citet{BF}.

For adjacent triples we estimate \(\Gamma(H)\) by \(\Gamma(\widehat H)\)
with error \(\op(b_m)\) in the operator norm induced by the Euclidean
norm \(\|\cdot\|_2\), where
\[
 \Gamma(u)=(\gamma_u(i-j))_{i,j=1}^m,\qquad b_m=m^{-1/2}+\sqrt{m/n}.
\]
Inversion can magnify this error. Taking \(M(u)=(\Gamma(u)+\lambda_m I)^{-1}\)
bounds each inverse norm by \(1/\lambda_m\), hence the error by
\(\op(b_m/\lambda_m^2)\). With \(\lambda_m=b_m^{1/3}\) both terms
\(\lambda_m,b_m/\lambda_m^2\) vanish. We put \(\widehat M=M(\widehat H)\)
and use the \emph{uncentred} columns in \eqref{eq:rows},
\begin{equation}\label{eq:white}
 W_m=\frac{\sqrt m\,|U^\top \widehat M V|}{\|U\|_2\|V\|_2},\qquad
 W_m^*=\frac{W_m}{q_m(\widehat H)},\qquad
 q_m(u)^2=\frac1m\operatorname{tr}\{(\Gamma(u)M(u))^2\}.
\end{equation}
For \(\sqrt m\,r_n\to h\), after scaling out the slopes,
\(m^{-1/2}x^\top\widehat M y=m^{-1/2}\xi^\top M(H)\eta+\spb(1)\)
(Supplement~\supref{app:efficient}). Rotating the whitened
pairs into an eigenbasis of \(\Gamma(H)\) gives the leading term
\(m^{-1/2}\sum_i[t_i'/(t_i'+\lambda_m)]a_i b_i\), with eigenvalues
\(t_i'\) and independent Gaussian pairs satisfying \(\E a_i b_i=r_n\).
Its exact null variance is \(q_m(H)^2\). Though \(q_m(\widehat H)\pr1\),
the correction matters in Table~\ref{tab:efficiency}.

For spaced Brownian triples (\(H=1/2\)) we can also use the
increments across the gaps. We order the observation times as
\(s_0,\ldots,s_k\), where eventually \(k=3m-1\). To give increments of
different lengths the same weight we put
\begin{equation}\label{eq:allreturns}
 D_i^X=\frac{X_{s_i}-X_{s_{i-1}}}{\sqrt{s_i-s_{i-1}}},
 \quad 1\le i\le k,\qquad
 J_m=\frac{\sqrt k\,|(D^X)^\top D^Y|}{\|D^X\|_2\|D^Y\|_2},
\end{equation}
and similarly for \(D^Y\). We set each statistic to zero if its denominator vanishes.

\begin{theorem}[Local power at the selected times]\label{th:efficiency}
Assume \eqref{eq:covG}--\eqref{eq:slope} with \(f,g,H\) fixed. Let
\(m\to\infty\) and let \(d\) distinct positive deterministic times,
\(d/m\to\kappa\in(0,\infty)\), be given. If \(\varphi_n\) is any test based
on these observations with \(\limsup_n\E_0\varphi_n\le\alpha\), and
\(\sqrt m\,r_n\to h\in\R\), then, for \(N\) standard normal,
\begin{equation}\label{eq:envelope}
 \limsup_n\frac{\E_{r_n}\varphi_n+\E_{-r_n}\varphi_n}{2}
 \le \PP\{|N+\sqrt\kappa\,h|>z_{1-\alpha/2}\}.
\end{equation}
The bound holds even for direct observations of the drivers.

For each of the following choices, the statistic converges in law to
\(|N+\sqrt\kappa\,h|\).
\begin{enumerate}
\item Take adjacent second differences with \(m/n\to0\), and use
\(W_m\) or \(W_m^*\). Here \(\kappa=1\) and \(H\) need not be known.
\item Under \eqref{eq:window} with \(H=1/2\), take \(J_m\). Here \(\kappa=3\).
\end{enumerate}
Rejecting above \(z_{1-\alpha/2}\) thus attains \eqref{eq:envelope}
for either sign and for the smaller power. If \(\sqrt m\,|r_n|\to\infty\),
each test has power tending to one under its stated assumptions.
\end{theorem}

\begin{proof}[Proof of the upper bound]

We first show that the covariance matrix of one driver has rank
\(d\). We use, for some \(C_H>0\),
\begin{equation}\label{eq:spectralid}
 |s|^{2H}=C_H\int_\R(1-\cos st)|t|^{-1-2H}\dd t .
\end{equation}
We change variables, noting that the integral at \(s=1\) is positive
and finite. For real \(c_j\) the variance of \(\sum_j c_jG^1_{t_j}\) is
\[
 \frac{C_H}{2}\int_\R\left|\sum_j c_j(e^{\ii t_jt}-1)\right|^2
 |t|^{-1-2H}\dd t .
\]
If this vanishes, the continuous sum inside the modulus vanishes
everywhere. Taking derivatives of orders \(1,\ldots,d\) at zero and
using the Vandermonde determinant at the distinct positive times
gives \(c_j=0\) for every \(j\).

We may therefore whiten the readings of the drivers as in
Theorem~\supref{th:rate}. From the resulting independent pairs \((a_i,b_i)\)
we form \(Z_d=d^{-1/2}\sum_i a_i b_i\). Under independence \(Z_d\law N\).
The likelihood ratio \(L_r\) satisfies
\[
 \log L_r=-\tfrac d2\log(1-r^2)
   +\frac{r\sqrt d\,Z_d-(r^2/2)\sum_i(a_i^2+b_i^2)}{1-r^2}.
\]
By the law of large numbers the two log likelihood ratios for
\(\pm r_n\) are \(\pm r_n\sqrt d\, Z_d-dr_n^2/2+\spb(1)\) under
independence. Since \(dr_n^2\to\kappa h^2\), the calculation in the
proof of Theorem~\supref{th:rate} gives
\(\E_0 L_{\pm r_n}^2=(1-r_n^2)^{-d}=O(1)\).
Thus \(L=(L_{r_n}+L_{-r_n})/2\) is uniformly
integrable and converges in law to \(\psi(N)\), where
\(\psi(t)=e^{-\kappa h^2/2}\cosh(\sqrt\kappa\,ht)\).
For \(z=z_{1-\alpha/2}\),
\[
 \tfrac12(\E_{r_n}\varphi_n+\E_{-r_n}\varphi_n)
 =\E_0(\varphi_n L)
 \le \psi(z)\E_0\varphi_n+\E_0(L-\psi(z))_+ .
\]
The upper limit is at most
\(\alpha\psi(z)+\E(\psi(N)-\psi(z))_+
 =\E[\psi(N)\mathbf1_{\{|N|>z\}}]\), by monotonicity in \(|N|\).
Integrating the two translated normal densities gives
\eqref{eq:envelope}. Every test of the transformed observations
also defines a test of the drivers by composition.
\end{proof}
We prove attainment in both designs in Supplement~\supref{app:efficient}.

\subsection{Correlations at two resolutions}\label{sec:twores}
What if we insert midpoints between the Brownian readings in
Section~\ref{sec:levels}? Following \citet[Section~1.3]{EVY} we
take \(X=G^1,Y=G^2\) in \eqref{eq:covG} with \(H=1/2,\ |r|<1\).

As in \citet[(1.1), version~1]{EVY}, we use the \(n\ge3\) left
endpoints \(i/n,\ 0\le i<n\), for the means \(\bar X_n,\bar Y_n\)
and the covariance and variances \(M_n=(A_n,D_{X,n},D_{Y,n})\),
with divisor \(n\). We also observe time one for centring. Write
\(\rho_n=\operatorname{corr}(M_n)\), with
\(\operatorname{corr}(a,b,c)=a/\sqrt{bc}\).
The two correlations have the same limit. Can their difference
still tell us whether the paths are independent?

Switching to right endpoints replaces \(X_0=0,Y_0=0\) by \(X_1,Y_1\),
changing the means by \(X_1/n,Y_1/n\) and the covariance by
\[
 C_n(X,Y)/n-X_1Y_1/n^2,\qquad
 C_n(X,Y)=X_1Y_1-X_1\bar Y_n-Y_1\bar X_n .
\]
The first term survives multiplication by \(n\). With left endpoints
throughout, the leading shift of \(n(A_n-A_{2n})\) is \(-C_n(X,Y)/4\)
(Supplement~\supref{app:twores}). Using each path twice gives the
variance shifts. We centre and scale the correlation change by
\begin{align*}
 \mu_n&=-\tfrac14\nabla\operatorname{corr}(M_n)\cdot
    (C_n(X,Y),C_n(X,X),C_n(Y,Y)),\\
 s_{n,r}^2&=\frac{(D_{X,n}D_{Y,n}-A_n^2)(D_{X,n}+D_{Y,n}-2rA_n)}
                {16 D_{X,n}^2D_{Y,n}^2}.
\end{align*}

We need at least three readings since two give zero determinant.
Joint Gaussianity matters too. For Brownian \(W\) and an independent
fair sign \(S\), \(W,SW\) are marginally Brownian with zero cross-covariance,
yet \(|\rho_n|=1\) almost surely and the scale vanishes.

\begin{theorem}[The two resolutions]\label{th:twores}
Under the jointly Gaussian model \eqref{eq:covG} with \(H=1/2,\ X=G^1,\ Y=G^2,\ |r|<1\),
we put \(Z_{n,r}=\{n(\rho_n-\rho_{2n})-\mu_n\}/s_{n,r}\).
Then \((Z_{n,r},X,Y)\law (N,X,Y)\), where \(N\) is standard normal and
independent of the paths. Put \(z=\Phi^{-1}(0.975)\), \(c=\Phi^{-1}(0.525)\).
The rules \(|Z_{n,0}|>z\) and \(|Z_{n,0}|<c\) have limiting rejection
probabilities
\begin{equation}\label{eq:twores}
 \Pi(r)=\E\mathcal T_z(V_r),\quad
 \Pi_{\rm small}(r)=1-\E\mathcal T_c(V_r),\qquad
 V_r=1-\frac{2rA}{D_X+D_Y},
\end{equation}
where \(\mathcal T_b(v)=2\Phi(-b/\sqrt v)\) for \(b,v>0\).
At \(r=0\) both probabilities equal \(0.05\).
For \(0<|r|<1\) we have
\(\Pi(r)<0.05<\Pi_{\rm small}(r)<1\). As \(|r|\uparrow1\),
\(\Pi(r)\to0\) and \(\Pi_{\rm small}(r)\to1\).
\end{theorem}

Why look near zero? If one Brownian path follows the other closely,
possibly with the sign reversed, adding midpoints hardly changes
their correlation. With the null scale our limiting observation is
\(\sqrt{V_r} N\), with \(N\) independent of \(V_r\). We find
\(\E V_r<1\) for \(r\ne0\), but a smaller mean variance alone
cannot tell us which rule has higher power. In Supplement~\supref{app:twores}
we prove both inequalities and show why using right endpoints for
the covariance alone, as in \citep[(1.2)--(1.3), version~1]{EVY},
raises the limiting size of the large-change rule above \(5\%\).

\clearpage

\section{Three questions about finite records}\label{sec:sim}

Our \repfile{TABLES.md}{table guide on GitHub} links every table
to the code and results. We use nominal level \(5\%\).
Unless otherwise stated we generated 5,000 pairs of paths per setting and used
\(B=99\) permutations for rank tests. In comparisons on the same
records we kept the permutations and the tie-breaking uniform fixed
across tests. Standard errors (SE) of percentages and of paired
differences are in percentage points.

\subsection{How often do we miss a ring?}

We take 128 increments on \([0,1]\) with each clock running
at rate one. For the shared clock we
generate four independent Poisson counts per cell, one per mark,
each of mean \(1/(4\cdot128)\). This lets two jumps cancel between
readings. For comparison we apply the same statistic \(T_m\) to
\eqref{eq:hermite} with \(H=1/2\), using the 27 pairs of spaced second
differences in \eqref{eq:mesh} at \(n=4096\).

\begin{table}[!htbp]
\setlength{\abovecaptionskip}{3pt}
\setlength{\belowcaptionskip}{6pt}
\centering
\caption{Rank test on \([0,1]\) using \(T_m\). Monte Carlo SE in percentage points.}\label{tab:mc}
\small
\begin{tabular*}{\linewidth}{@{\extracolsep{\fill}}llrrr@{}}
\toprule
Readings & Model & Rejections & Rate (\%) & SE\\
\midrule
Counter increments & Separate clocks & 247 & 4.94 & 0.31\\
 & Common clock & 3,138 & 62.76 & 0.68\\
\addlinespace
Local differences & \(r=0\) & 253 & 5.06 & 0.31\\
 & \(r=0.5\) & 3,231 & 64.62 & 0.68\\
 & \(r=0.9\) & 4,742 & 94.84 & 0.31\\
\bottomrule
\end{tabular*}
\end{table}

We read the common-clock row of Table~\ref{tab:mc} in two ways. Of the 1,847
records without a ring we rejected 86 by randomisation alone.
Of the remaining 3,153 we rejected 3,052. The two percentages
of interest are therefore
\[
  \frac{86+3052}{5000}=62.76\%\quad\text{overall},\qquad
  \frac{3052}{3153}\simeq96.80\%\quad\text{given at least one ring}.
\]
We compare the first with the unconditional power bound. For the
second we use information available to us in the simulation. We know
when the clock rang, even if the increments cancelled between readings.

In 94 of the 101 misses there were two jumps in different cells
and their products had opposite signs. Recall Example~\ref{ex:two}.
A permutation matching only one jump may give a larger value of the
statistic than the correct pairing. Table~\supref{tab:misses} in the
supplement gives the calculation. Doubling the weight on the
squared increments recovered all 94 cases in these records.
We chose that weight after seeing the misses, so this is an
exploratory comparison. The parity test in the proof of
Theorem~\supref{th:finite} rejected in \(64.68\%\) of the same records,
a gain over \(T_m\) of \(1.92\) points (paired SE \(0.19\)).
The optimal grid power is about \(64.949\%\).

\subsection{What does a zero Fourier discrepancy tell us?}

We return to the jumps of magnitudes \(2\pi\) and \(2\pi/\sqrt2\)
in Supplement~\supref{sec:lattice}. At the scales \(1,\sqrt2\) in
\(\mathcal E_6\), one exponential is constant, so all four empirical
discrepancies vanish under every permutation. We choose the sign
correlation to cancel the population error at \((\sqrt3,\sqrt3)\).
Its sample value still fluctuates. With 128 increments these five
locations gave 548 rejections in 5,000 trials. Adding
\((\sqrt3,-\sqrt3)\), where the error survives, gave 5,000,
a gain of \(89.04\) points (paired SE \(0.44\)).

Can we explain this excess power with a single location?
We give each counter a rate-one Poisson clock and jumps uniform
on \(\{\pm1,\pm2,\pm3\}\). We synchronise the times and signs
of jumps of magnitude \(k\), leaving the other clocks independent.

We choose successively \((a,k,\delta)=(\pi/6,3,1)\) and
\((\pi/2,1,1/3)\). In both cases \(ak=\pi/2\), so for a common
jump of sign \(S\) we have \(e^{\ii akS}=\ii S\) and
\(\E[(\ii S-1)^2]=0\). Hence \(F(a,a)=0\).
Using only \((a,a)\) at \(m=512\), we reject in \(13.50\%\)
and \(8.58\%\) of trials, respectively. From \eqref{eq:zerolimit}
we obtain limiting powers of \(13.084\%\) and \(8.726\%\).
With both signs we reject in \(100.00\%\) and \(98.12\%\) of the
same trials (Tables~\supref{tab:pure} and~\supref{tab:margin}).

At the positive location, pairing independent copies leaves the
mean of the product of centred exponentials at zero but changes
its fluctuations. In Supplement~\supref{app:spectral} we calculate
the eigenvalues that determine the two limiting laws.

Can we even get power tending to one at a zero? By
Theorem~\ref{th:longtests} we must move the location. We give the
paths a shared standard symmetric Cauchy process \(Z\) and independent
symmetric stable noises \(L,L'\), independent also of \(Z\), with
characteristic function \(e^{-|t|^\beta}\) at time one. Here
\(0<\beta\le2\) is the stability index. Cauchy noise corresponds to \(\beta=1\).
We put
\[
 X=Z+L,\qquad Y=Z+L'.
\]
For the independent control we replace \(Z\) in \(Y\) by an
independent copy. For \(m\) unit increments we set \(a_m=m^{-1/8}\).
Since \(e^{-2a_m}=(e^{-a_m})^2\), for the shared pair we get
\[
 F(a_m,a_m)=0,\qquad F(a_m,-a_m)=e^{-2a_m^\beta}(1-e^{-2a_m}).
\]
If we reverse the sign of \(Y\), we interchange the two expressions.

\begin{table}[!htbp]\centering
\small\setlength{\belowcaptionskip}{5pt}
\caption{The Cauchy example. Rejections in per cent with Monte Carlo SE
in parentheses. With \(a_m=m^{-1/8}\), we use \((a_m,a_m)\) alone
(Positive) or add \((a_m,-a_m)\) (Both). We calculate the last row
from Proposition~\supref{th:movingzero}.}\label{tab:moving}
\begin{tabular*}{\linewidth}{@{\extracolsep{\fill}}llrrr@{}}
\toprule
Component & Locations & \(\beta=1\)&\(\beta=1/2\)&\(\beta=1/4\)\\
\midrule
\multicolumn{5}{@{}l}{\emph{Simulation, \(m=512\)}}\\
Separate & Positive & 4.88 (0.30)&5.02 (0.31)&5.10 (0.31)\\
 & Both & 5.26 (0.32)&5.22 (0.31)&5.16 (0.31)\\
Shared & Positive & 6.12 (0.34)&5.24 (0.32)&4.66 (0.30)\\
 & Both & 100.00 (0.00)&99.52 (0.10)&89.50 (0.43)\\
 & Fixed \(\mathcal E_6\) &74.70 (0.61)&91.64 (0.39)&97.50 (0.22)\\
\midrule
\multicolumn{5}{@{}l}{\emph{Theoretical limit, \(m\to\infty\)}}\\
Shared & Positive &100&21.766&5\\
\bottomrule
\end{tabular*}
\end{table}

With a shared component and \(\beta=1\), we rejected in \(6.12\%\)
of trials at \(m=512\) using only \((a_m,a_m)\). What happens as we
collect more increments? If we keep both frequencies at \(512^{-1/8}\),
the power tends to \(6.651\%\) (Supplement~\supref{app:stable}).
If we recalculate \(a_m=m^{-1/8}\) as \(m\) grows, the power tends
to one. With both signs we already rejected in every trial at
\(m=512\), hence the zero estimated SE.

To see why convergence can be so slow, we compare the second moment
of the product of centred exponentials with its value under independent
pairing. At \(m=512\) we get ratios of just \(1.109\) for \(\beta=1\)
and \(1.040\) for \(\beta=1/2\). Even at \(m=2^{24}\) the characteristic
functions give \(2.350\) and \(1.221\), respectively. The first ratio
tends to infinity and the second to two. Although \(F(a_m,a_m)=0\) for
every \(m\), the observed and permuted discrepancies can vanish
at different rates.

With finite moments we also tried the single location of
Theorem~\ref{th:singlemoment} on the counters with independent
Brownian noise (Table~\supref{tab:singlemoment}). At \(m=128\) we
gained \(7.70\) points by using \((a,a/\log(1/a))\) in place of
\((a,\pm a)\). At \(m=4096\) we lost \(28.64\). Both the number
and the positions changed. At \(m=128\) the second argument
\(0.899\) still exceeds \(a=0.545\). At \(m=4096\) it is \(0.340\)
against \(0.354\).

\Needspace{22\baselineskip}
\subsection{Using 86 or 252 levels}

We can form 84 second differences from 86 adjacent levels or from
252 levels in spaced triples. What does each design let us recover? For \eqref{eq:hermite} with \(H=1/2\) we take \(n=65{,}536\) and
\(m=84\). On independent paths the rank test using spaced triples
rejected in \(5.56\%\) of 5,000 trials. Moving the same number of
triples next to one another raised this to \(10.58\%\)
(Table~\supref{tab:stride}). The limit is \(10.75\%\).
In a separate experiment with 10,000 trials, correcting the
observed linear term as in \eqref{eq:adjcorrect} reduced the
adjacent rank percentage from \(10.10\) to \(5.14\)
(Table~\supref{tab:adjdiag}).

For Table~\ref{tab:efficiency} we use normal cutoffs and
\(r=h/\sqrt m\). We keep the observation times fixed within each panel.

\begin{table}[!htbp]\centering\small\setlength{\belowcaptionskip}{5pt}
\caption{Brownian drivers in \eqref{eq:hermite}. Rejection percentages
with analytic cutoffs over 20,000 trials. The last column compares the
last and first tests in each panel, in percentage points (paired SE).}
\label{tab:efficiency}
\begin{tabular*}{\linewidth}{@{\extracolsep{\fill}}rrrrr@{}}
\toprule
\multicolumn{5}{@{}l}{\emph{Spaced triples, 252 levels}}\\
\(h\)&\(mT_m\)& & All returns \(J_m\)&Difference (SE)\\
\midrule
0&5.470&&5.075&\(-0.395\) (0.199)\\
1&16.675&&37.615&20.940 (0.357)\\
2&49.035&&88.100&39.065 (0.362)\\
\midrule
\multicolumn{5}{@{}l}{\emph{Adjacent triples, 86 levels}}\\
\(h\)&\(m\widetilde T_m\)&\(W_m\)&\(W_m^*\)&Difference (SE)\\
\midrule
0&5.455&0.065&4.845&\(-0.610\) (0.108)\\
1&13.425&0.540&13.935&0.510 (0.149)\\
2&37.325&5.630&41.015&3.690 (0.202)\\
\bottomrule
\end{tabular*}
\end{table}

At \(h=2\) we gain \(39.065\) points in the spaced panel by taking
all 251 returns, including those across the gaps between triples.
In the adjacent panel \(W_m^*\) reweights the 84 successive differences
of the 85 returns and we gain \(3.690\) points. Within each panel
we compare tests on the same observations.

The scale \(q_m(\widehat H)\) in \eqref{eq:white} averaged only \(0.607\).
Without this adjustment we rejected on 13 of 20,000 independent
records. Dividing by this scale raised the count to 969. The power
differences include the effect of unequal finite-sample sizes
(Supplement~\supref{app:effsim}).

For the Brownian levels of Theorem~\ref{th:twores} we first change
only the covariance endpoints
at \(n=1024\). On the same independent paths the large-change rule
rejects in \(5.140\%\) of trials with left endpoints throughout and
\(27.770\%\) with mixed endpoints (Table~\supref{tab:resolutions}a).

Now we keep left endpoints and change the rejection region. On
20,000 fresh pairs with \(r=0.90\), we reject 26 times for large
absolute changes and 2,101 times for small ones. Under independence
the corresponding percentages in this experiment are \(5.230\%\)
and \(4.670\%\) (Table~\supref{tab:resolutions}b). Neither rule is
consistent at a fixed \(0<|r|<1\).

\clearpage

\section{Conclusion. Did the clock ever ring?}\label{sec:concl}

\begingroup
\setlength{\parskip}{3pt}
Let us return to our two counters. At each ring of a common Poisson
clock we toss two fair coins independently. Each coin tells us whether
to move its counter up or down one step. Suppose we start both counters
at zero and return an hour later to find them both at zero again.

Two questions run through this experiment. \emph{How can we recognise
dependence between two processes? How much of it can we discover
from one pair of paths?}

Let us repeat the experiment, this time allowing the final readings
to vary. Stochastic Transport Calculus leads us to ask which products
change their mean when we replace one counter by an independent copy.
Since the coins choose the directions independently, the product of
the increments has mean zero either way.

What if we square each increment first? After two rings each counter
is equally likely to be back at zero or two steps away. Its squared
increment is zero or four, with mean two. In general, given the count,
the squares are independent and each has that count as its mean.
With a shared clock the mean of their product is the mean of the
squared count. With independent clocks it is the square of the mean
count. The difference is the variance of the count, which for a
Poisson clock equals the expected number of rings.

How much can we learn from one record? By watching for longer we can
estimate the rate at which the clock rings. By reading more often over
a fixed hour we can recover how many times it actually rang. For a
bivariate L\'evy process we multiply the two jump sizes at each
simultaneous jump and square the product. As we refine the grid our
estimate converges in probability to the sum of these squares even
when its expectation is infinite.

When moments fail to exist, we compare products of bounded exponentials.
For L\'evy increments of fixed duration we can decide independence
from exact joint and marginal characteristic function values at six
carefully chosen frequency pairs. With a growing record, two pairs
moving towards zero give us a consistent test.

In our Cauchy example the paths share a Cauchy process and each has
its own independent Cauchy noise. Here even one moving pair suffices.
With \(m\) increments we take \((a_m,a_m)\), where \(a_m=m^{-1/8}\).
The population discrepancy is zero for every \(m\), yet our estimate
shrinks more slowly than its shuffled copies. Using this pair alone,
we rejected in only \(6.12\%\) of trials at \(m=512\)
(Table~\ref{tab:moving}). As we move the pair towards zero at this
rate, our power tends to one.

What if we observe two fractional Brownian paths through unknown
smooth transformations? We assume that each transformation has a
nonzero slope at the point we study. We normalise adjacent second
differences to remove the slopes to first order and weight the
differences to account for their dependence. Averaged over two
opposite local correlations, our limiting power matches the best
attainable from the underlying paths at those same times.

Even for directly observed Brownian paths, the timing of our readings
matters. If we add a reading at every midpoint, an unusually
\emph{small} standardised change in sample correlation can reveal dependence.

Let us go back to the hour we missed. If the clock rang twice and
each coin showed heads once and tails once, one reading between the
rings would have told us more than a thousand taken after the second.
If the clock stayed silent, continuous observation would have told
us for certain that neither counter moved. It could not have told
us whether they shared a clock.
\par\endgroup

\paragraph{Supplement and reproducibility.}
We give the remaining proofs in the
\ghfile{supplement/testing_path_independence_supplement.pdf}{online supplement}
and collect the open questions in Section~\supref{app:questions}.
Our \repfile{TABLES.md}{table guide} links each experiment to its
\repfile{EXPERIMENTS.md}{design and seeds}, \repfile{reproduce.py}{replication code}
and recorded results. We provide \repfile{README.md}{instructions} and a
\ghfile{REFERENCES.md}{linked bibliography}. The file links in this paper use
\href{\repoURL/tree/d65894432366a292329d1e0a1dde9ffe0d987e61}{commit \texttt{d6589443}}.
\par\smallskip\noindent
\url{https://github.com/colena/testing-path-independence}

\clearpage
\phantomsection
\end{document}